\documentclass[11pt]{article}
\usepackage{hyperref}
\usepackage{amsmath}  
\usepackage{amssymb}   
\usepackage{graphicx}  
\usepackage{tikz}      
\usepackage{booktabs}  
\usepackage{array}
\usetikzlibrary{shapes, arrows, positioning, calc}
\usepackage{booktabs}
\newcommand{\Var}{\operatorname{Var}}
\newcommand{\Cov}{\operatorname{Cov}}

\newcommand{\E}{\mathrm{E}}
\usepackage{amsmath,amssymb,amstext,amsthm}
\usepackage{mathtools}
\usepackage{algorithm}
\usepackage{algorithmicx}
\usepackage{algpseudocode}
\usepackage{lscape}
\usepackage{graphicx}
\usepackage{color}
\usepackage{xcolor}
\usepackage{nicematrix}
\usepackage[numbers]{natbib}
\usetikzlibrary{shapes.geometric}
\usepackage[flushleft]{threeparttable}
\usepackage{subcaption}
\usepackage{multirow}
\usepackage{booktabs}
\usepackage{longtable}
\usepackage{makecell}
\newtheorem{theorem}{Theorem}
\newtheorem{example}{Example}
\newtheorem{lemma}{Lemma}
\newtheorem{corollary}{Corollary}
\newtheorem{remark}{Remark}

\begin{document}
\baselineskip 17pt
\title{\Large\bf  Asymptotic confidence intervals under optimal ranked set sampling design with
	real-world applications}
\author{\large Mengjuan Fu$^{a}$, Wangxue Chen$^{a,}$\footnote{E-mails: chenwangxue@jsu.edu.cn; chenwangxue2015@163.com (Chen), amelsawah@bnbu.edu.cn (Elsawah)} and A. M. Elsawah$^{b,c,d}$ \\
{\footnotesize $^a$ {\it Department of Mathematics and Statistics, Jishou University, Jishou 416000, China}}\\
{\footnotesize $^b$ {\it Department of Statistics and Data Science, Faculty of Science and Technology,}}\\
{\footnotesize {\it Beijing Normal-Hong Kong Baptist University, Zhuhai 519087, China}}\\
{\footnotesize $^c$ {\it Guangdong Provincial/Zhuhai Key Laboratory of Interdisciplinary Research and Application for Data Science,}}\\
{\footnotesize {\it BNBU, Zhuhai 519087, China}}\\
{\footnotesize $^d$  {\it Department of Mathematics, Faculty of Science, Zagazig University, Zagazig 44519, Egypt}}
}
\date{}
\maketitle
\begin{abstract}
 Sampling methods play a vital role in all kinds of disciplines, such as engineering, ecology, and industrial processes. Ranked set sampling design (RSSD) improves estimation efficiency over simple random sampling design (SRSD) by using auxiliary ranking information. For symmetric distributions, optimal allocation of RSSD (OARSSD) units minimizes the variance of the best linear unbiased estimator (BLUE) of the population mean. However, the large‑sample properties of these BLUEs under OARSSD have remained unestablished, preventing the construction of valid asymptotic confidence intervals (ACIs) and the assessment of ranking errors. This paper fills this gap by rigorously proving consistency and asymptotic normality of the BLUEs under OARSSD for symmetric distributions. We derive explicit ACIs, compute their lengths, and extend the theory to the case of imperfect ranking using the Dell–Clutter error model. Efficiency gains increase with set and sample size, showing optimal allocation provides practical, theoretically grounded improvements even when ranking is imperfect. This work establishes the first asymptotic theory for OARSSD under symmetry, delivering ACIs substantially more precise and reliable than existing methods under both perfect and imperfect ranking. Finally, a data analysis with real data validates our theoretical findings.
\end{abstract}
\section{Introduction}

Statistical inference fundamentally depends on the quality of sampled data. To enhance inferential efficiency, various sampling designs have been proposed. Ranked set sampling design (RSSD), introduced by \cite{1} for estimating forage yields, is a powerful and cost-effective data collection technique.  

This technique is useful for cases when the variable of interest can be more easily ranked than quantified. This is the case in many ecological studies. For example, the ranking of hazardous waste sites with respect to their contamination levels can be made easier by a visual inspection of defoliation or soil discoloration, while making actual measurement of toxic chemicals and assessing their environmental impact may be very costly (see \cite{1-1}). \cite{1-2} comprehensively elaborates the cost-effective application of RSSD in ecological field research by theoretical deduction and stream habitat data. Other ecological applications of RSSD include estimate pasture yield \cite{1}, mass herbage in a paddock \cite{Cobby1985}, forage yields \cite{Halls1966}, and shrub phytomass \cite{Martin1980, Muttlak1992}. 

The standard RSSD procedure is as follows. First, draw $n$ independent random sets, each of size $m$, from the population. Second, rank the $m$ units within each set by a judgment method (e.g., visual inspection or a concomitant variable) that does not require precise measurement. Third, select and measure one unit from each set according to a predetermined rank order. Let $r_i$ be the number of sets from which the $i$th smallest rank is quantified, $i=1,\dots,m$. The total sample size is $n = \sum_{i=1}^m r_i$. When all $r_i$ are equal, the design is called balanced RSSD (BRSSD); otherwise, it is unbalanced. \cite{2} provided a rigorous mathematical foundation for RSSD, and since then numerous theoretical and applied developments have emerged (see \cite{3} for a comprehensive review).

A key practical issue in RSSD is that ranking is often imperfect, leading to errors. \cite{4} proved that even under imperfect ranking, the RSSD-based estimator of the population mean is at least as efficient as the simple random sampling design (SRSD) estimator with the same sample size. RSSD has been successfully applied to a wide range of statistical problems, including estimation of the population mean \cite{5,Ayech2015,6,7,8}, estimation of the population variance \cite{9,9-1}, estimation of the cumulative distribution function \cite{10,Frey2018,Frey2023}, extropy \cite{11,12,13,14}, reliability \cite{15,16,17,18,19}, hypothesis testing \cite{Frey2019,20-1,20-2}, parameter estimation for various distributions \cite{21,22,23,24,24-0}, and location-scale estimation \citep{24-1,24-2,24-3,24-4}.

\cite{Ahn2014} discussed confidence intervals for the population mean based on asymptotic normality under BRSSD. BRSSD is natural when no distributional information is available, if the underlying distribution is known to be symmetric, one can improve efficiency further by optimally allocating the $r_i$ to different rank orders. \cite{25} proposed a class of best linear unbiased estimators (BLUEs) for the population mean under symmetric distributions and derived the optimal allocation that minimizes the estimator's variance. Their finite-sample results showed substantial gains over both SRSD and BRSSD.

Despite these clear finite-sample advantages, \cite{25} did not investigate the large-sample properties of the BLUEs under optimal allocation RSSD (OARSSD). No results on consistency or asymptotic normality of these estimators have been established, valid asymptotic confidence intervals (ACIs) for the population mean under OARSSD have never been constructed, and the impact of ranking errors on the asymptotic behaviour of these optimal estimators remains completely unexplored. This lack of large-sample theory severely limits the practical application of OARSSD in settings where interval estimation and hypothesis testing are required, especially for large samples.

This paper fills these gaps by developing a complete asymptotic theory for the BLUEs of the population mean under OARSSD for symmetric distributions. Our main contributions are fourfold:
\begin{enumerate}
	\item \textit{Theoretical framework}: We rigorously prove weak consistency and asymptotic normality for the BLUEs under all three optimal allocation schemes described in \cite{25}.
	\item \textit{Asymptotic inference}: We construct explicit asymptotic confidence intervals for the population mean and derive their lengths.
	\item \textit{Imperfect ranking extension}: We extend the theoretical results to imperfect ranking using the Dell–Clutter error model \cite{4}, providing the first asymptotic inference tools for OARSSD under practical ranking errors.
	\item \textit{Practical application}: We illustrate the utility of OARSSD using a real dataset \cite{52}, demonstrating efficiency gains in practical settings.
\end{enumerate}

Extensive simulations for normal and uniform distributions support our theory and reveal substantial practical gains. Under perfect ranking, the proposed ACIs are up to 54\% shorter (for $m=7$, $n=60$) than SRSD-based ACIs and also outperform BRSSD in both length and coverage accuracy; coverage probabilities deviate by less than 0.5\% from the nominal 95\% level in many cases. Under imperfect ranking (error variance $\tau^2=1$), the optimal allocation ACIs remain up to 6–24\% shorter than SRSD-based ACIs and up to 2–5\% shorter than BRSSD-based ACIs, while maintaining coverage probabilities significantly closer to the nominal level. Efficiency gains increase with set size $m$ and sample size $n$, demonstrating that optimal allocation provides a practical, theoretically grounded tool for high-precision interval estimation even when ranking is imperfect. Finally, a data analysis with real ecological data validates our theoretical findings.

The remainder of this paper is organised as follows. Section 2 presents the mathematical framework, notation, and key lemmas from \cite{25}. Section 3 establishes the large-sample properties of the BLUEs under optimal allocation RSSD and constructs the corresponding ACIs. Sections 4–7 present numerical comparisons under perfect and imperfect ranking against SRSD and BRSSD. Section 8 demonstrates our approach using a real dataset. Section 9 gives a discussion for uniform distribution. Section 10 concludes with a discussion and future directions.
\section{Mathematical framework, notation, and preliminaries}
\label{sec:framework}

This section establishes the notation, assumptions, and key results from \cite{25} that underpin our asymptotic theory. We describe the population, the sampling designs (SRSD, BRSSD, and OARSSD), the data structures they produce, and the three lemmas that characterise the optimal BLUEs.

Let the population of interest have a continuous distribution with cumulative distribution function (CDF) $F(x)$ and probability density function (PDF) $f(x)$. We assume the distribution is \textit{symmetric} about its mean $\mu$, i.e., $f(\mu + x) = f(\mu - x)$ for all $x$. Denote the population mean by $\mu$ and the population variance by $\sigma^2 = \operatorname{Var}(X) < \infty$.

Under SRSD, a random sample $\{X_1, X_2, \dots, X_n\}$ is drawn independently and identically distributed (IID) from $F$. The sample mean
\[
\hat\mu_{\text{SRSD}} = \frac{1}{n}\sum_{i=1}^n X_i
\]
is unbiased with variance $\sigma^2/n$, and by the central limit theorem (CLT),
\[
\sqrt{n}\,(\hat\mu_{\text{SRSD}} - \mu) \xrightarrow{d} N(0,\sigma^2).
\]

 An RSSD is characterised by three parameters: the set size $m$, the allocation vector $(r_1,\dots,r_m)$ with $r_i \ge 0$ and $\sum_{i=1}^m r_i = n$, and the ranking mechanism. The sampling steps are:
\begin{enumerate}
\item Draw $n$ independent random sets, each containing $m$ units, from the population.
\item Within each set, rank the $m$ units by a judgment method (e.g., visual inspection or a concomitant variable) without actual measurement. This produces an ordering from smallest (rank 1) to largest (rank $m$).
\item For $i = 1,\dots,m$, select and measure the unit with rank $i$ from exactly $r_i$ of the sets.
\end{enumerate}
The measured values are denoted by
\[
\{X_{(i:m)k}: i=1,\dots,m;\; k=1,\dots,r_i\},
\]
where $X_{(i:m)k}$ is the $k$‑th measurement corresponding to the $i$‑th order statistic in a set of size $m$. The total sample size is $n = \sum_{i=1}^m r_i$. The data can be visualised as a collection of $m$ groups (ranks), each containing $r_i$ IID observations from the distribution of the $i$‑th order statistic.

When $r_i = r$ for all $i$, the design is called \textit{balanced}. Then $n = m r$. Balanced allocation is natural when no prior information about the underlying distribution is available. The data form an $r \times m$ matrix:
\[
\begin{pmatrix}
X_{(1:m)1} & X_{(2:m)1} & \cdots & X_{(m:m)1} \\
X_{(1:m)2} & X_{(2:m)2} & \cdots & X_{(m:m)2} \\
\vdots & \vdots & \ddots & \vdots \\
X_{(1:m)r} & X_{(2:m)r} & \cdots & X_{(m:m)r}
\end{pmatrix},
\]
where each column corresponds to a fixed rank and each row to a cycle.

 For symmetric distributions, \cite{25} derived the optimal allocation that minimises the variance of the  BLUE of $\mu$. Let
\[
{\mu _{(i:m)}} = E[{X_{(i:m)}}] = E[{X_{(i:m)k}}],\qquad \sigma _{(i:m)}^2 = {\mathop{\rm Var}\nolimits} ({X_{(i:m)}}) = {\mathop{\rm Var}\nolimits} ({X_{(i:m)k}})
\]
denote the mean and variance of the $i$‑th order statistic. By symmetry,
\[
\mu_{(i:m)} + \mu_{(m-i+1:m)} = 2\mu, \qquad \sigma_{(i:m)}^2 = \sigma_{(m-i+1:m)}^2.
\]
When $m$ is odd, define $M = (m+1)/2$ as the index of the median rank.

The optimal allocation depends on the relative magnitudes of the order statistic variances. Three mutually exclusive cases arise:

\begin{itemize}
\item \textbf{Case I (two symmetric ranks):} The minimum variance among the first $M$ ranks is attained at $j < M$ (or $j=M$ under certain conditions). The optimal allocation assigns all measurements to ranks $j$ and $m-j+1$, with $r_j \approx n/2$ and $r_{m-j+1} \approx n/2$. All other $r_i = 0$.
\item \textbf{Case II (only the median rank):} If the median rank has the smallest variance, the optimal allocation concentrates all $n$ measurements on the median rank: $r_M = n$.
\item \textbf{Case III (mixed allocation):} When $n$ and $m$ are both odd and the variances satisfy $\frac{n-1}{n}\sigma_{(M:m)}^2 < \sigma_{(j:m)}^2 < \sigma_{(M:m)}^2$ for some $j<M$, the optimal allocation places $(n-1)/2$ measurements on rank $j$, $(n-1)/2$ on rank $m-j+1$, and one measurement on the median rank $M$.
\end{itemize}
The following three lemmas, restated from \cite{25}, formally present the optimal allocations, the corresponding BLUEs, and their variances.
\begin{lemma}[Case I: Two symmetric ranks]\label{lem:case1}
If either of the following conditions is satisfied:  
\\ (a) at least one of $n$ or $m$ is even, and $j < M$, where $j = \arg\min_{1 \le i \le M}\sigma_{(i:m)}^2$,  
\\ (b) both $n$ and $m$ are odd, and $\sigma_{(j:m)}^2 \le \frac{n-1}{n}\sigma_{(M:m)}^2$, where $j = \arg\min_{1 \le i < M}\sigma_{(i:m)}^2$,  
\\then the optimal allocation is  
\[
r_j = \left\lfloor \frac{n}{2} \right\rfloor,\quad r_{m-j+1} = r_j^* = \left\lceil \frac{n}{2} \right\rceil,
\]  
and all other $r_i$ vanish. The BLUE and its variance are  
\[
\hat\mu_j(n) = \frac12\left(\frac1{r_j}\sum_{k=1}^{r_j}X_{(j:m)k} + \frac1{r_j^*}\sum_{k=1}^{r_j^*}X_{(m-j+1:m)k}\right),
~
\operatorname{Var}\bigl(\hat\mu_j(n)\bigr) =
\begin{cases}
\dfrac{\sigma_{(j:m)}^2}{n}, & n \text{ even},\\[10pt]
\dfrac{n\,\sigma_{(j:m)}^2}{n^2-1}, & n \text{ odd}.
\end{cases}
\]
\end{lemma}

\begin{lemma}[Case II: Only the median rank]\label{lem:case2}
If either of the following conditions is satisfied:  
\\ (a) at least one of $n$ or $m$ is even, and $j = M$, where $j = \arg\min_{1 \le i \le M}\sigma_{(i:m)}^2$,  
\\ (b) both $n$ and $m$ are odd, and $\sigma_{(M:m)}^2 \le \sigma_{(j:m)}^2$, where $j = \arg\min_{1 \le i < M}\sigma_{(i:m)}^2$,  
\\then the optimal allocation is $r_M = n$ and all other $r_i$ vanish. The BLUE and its variance are  
\[
\hat\mu_M(n) = \frac1n\sum_{k=1}^{n}X_{(M:m)k},\qquad
\operatorname{Var}\bigl(\hat\mu_M(n)\bigr) = \frac{\sigma_{(M:m)}^2}{n}.
\]
\end{lemma}

\begin{lemma}[Case III: Mixed allocation]\label{lem:case3}
If $n$ and $m$ are both odd, and  
\[
\frac{n-1}{n}\sigma_{(M:m)}^2 < \sigma_{(j:m)}^2 < \sigma_{(M:m)}^2,
\]  
where $j = \arg\min_{1 \le i < M}\sigma_{(i:m)}^2$, then the optimal allocation is  
\[
r_j = r_{m-j+1} = \frac{n-1}{2},\quad r_M = 1,
\]  
and all other $r_i$ vanish. Define the weight
\[
W =\left(\frac{n-1}{\sigma_{(j:m)}^2}\right)\left(\frac{n-1}{\sigma_{(j:m)}^2 }+\frac{1}{\sigma_{(M:m)}^2}\right)^{-1}.
\]
The BLUE is a weighted average:
\[
\hat\mu_{\text{mix}} = W\hat\mu_j(n-1) + (1-W)\hat\mu_M(1),
\]
and its variance is
\[
\operatorname{Var}\bigl(\hat\mu_{\text{mix}}\bigr) = \left(\frac{n-1}{\sigma_{(j:m)}^2 }+\frac{1}{\sigma_{(M:m)}^2}\right)^{-1}.
\]
\end{lemma}

These lemmas completely characterise the optimal allocation and the corresponding BLUEs for symmetric distributions. In Section~\ref{sec:optimal_ACI} we establish the large‑sample properties of these estimators and construct asymptotic confidence intervals.
\section{Asymptotic confidence intervals using OARSSD}
\label{sec:optimal_ACI}

For any consistent and asymptotically normal estimator $\hat\mu$ of $\mu$ satisfying
\[
\sqrt{n}\,(\hat\mu - \mu) \xrightarrow{d} N(0, V),
\]
where $V$ is the asymptotic variance, an asymptotic $100(1-\alpha)\%$ confidence interval (ACI) is
\[
\hat\mu \pm z_{\alpha/2} \sqrt{\widehat{\operatorname{Var}}(\hat\mu)},
\]
with $z_{\alpha/2}$ the upper $\alpha/2$ quantile of the standard normal distribution, and $\widehat{\operatorname{Var}}(\hat\mu)$ a consistent estimator of $V/n$. In this section we construct such ACIs for the BLUEs under optimal allocation RSS, using unbiased variance estimators based on the measured order statistics. The data are arranged as described in Section~2: for each selected rank $i$, we have $r_i$ IID observations $\{X_{(i:m)k}\}_{k=1}^{r_i}$. The three optimal allocation cases (Lemmas~\ref{lem:case1}–\ref{lem:case3}) are treated separately.
\subsection{Case I: Two symmetric ranks}
Under the conditions of Lemma~\ref{lem:case1}, the optimal allocation assigns all measurements to ranks $j$ and $m-j+1$, with $r_j = \lfloor n/2\rfloor$ and $r_{m-j+1} = \lceil n/2\rceil$. The BLUE is
\[
\hat\mu_j(n) = \frac12\Biggl(\frac1{r_j}\sum_{k=1}^{r_j}X_{(j:m)k} + \frac1{r_{m-j+1}}\sum_{k=1}^{r_{m-j+1}}X_{(m-j+1:m)k}\Biggr).
\]
\begin{theorem}[Consistency of $\hat\mu_j(n)$]\label{thm:consistency_j}
As $n\to\infty$, $\hat\mu_j(n)$ converges in probability to $\mu$:
\[
\hat\mu_j(n) \xrightarrow{P} \mu.
\]
\end{theorem}
\begin{proof}
Because the underlying distribution is symmetric and has finite variance, the order statistic variances $\sigma_{(i:m)}^2$ are bounded. Hence there exists a constant $C>0$ such that $\sigma_{(j:m)}^2 \le C$. From Lemma~\ref{lem:case1},
\[
\operatorname{Var}\bigl(\hat\mu_j(n)\bigr) \le 
\begin{cases}
\dfrac{C}{n}, & n \text{ even},\\[8pt]
\dfrac{n C}{n^2-1}, & n \text{ odd}.
\end{cases}
\]
In both cases, $\operatorname{Var}(\hat\mu_j(n)) = O(1/n)$. For any $\varepsilon>0$, Chebyshev's inequality gives
\[
P\bigl(|\hat\mu_j(n)-\mu| \ge \varepsilon\bigr) \le \frac{\operatorname{Var}(\hat\mu_j(n))}{\varepsilon^2} \to 0 \quad\text{as } n\to\infty.
\]
Thus $\hat\mu_j(n) \xrightarrow{P} \mu$.
\end{proof}
\begin{theorem}[Asymptotic normality of $\hat\mu_j(n)$]\label{thm:normality_j}
As $n\to\infty$,
\[
\sqrt{n}\,\bigl(\hat\mu_j(n) - \mu\bigr) \xrightarrow{d} N\bigl(0,\sigma_{(j:m)}^2\bigr),~\sigma_{(j:m)}^2 = \operatorname{Var}(X_{(j:m)}).
\]
\end{theorem}
\begin{proof}
We treat even and odd $n$ separately.

\noindent\textbf{Case 1: $n$ odd.} Then $r_j = \frac{n-1}{2}$, $r_{m-j+1} = \frac{n+1}{2}$. Write
\[
\sqrt{n}\bigl(\hat\mu_j(n)-\mu\bigr) = \frac{\sqrt{2}}{2}\Biggl[
\sqrt{\frac{n}{n-1}}\sqrt{\frac{n-1}{2}}\left(\frac{2}{n-1}\sum_{k=1}^{(n-1)/2}X_{(j:m)k} - \mu_{(j:m)}\right)
\]
\[
+ \sqrt{\frac{n}{n+1}}\sqrt{\frac{n+1}{2}}\left(\frac{2}{n+1}\sum_{k=1}^{(n+1)/2}X_{(m-j+1:m)k} - \mu_{(m-j+1:m)}\right)
\Biggr].
\]
By the CLT applied to the IID sequences $\{X_{(j:m)k}\}$ and $\{X_{(m-j+1:m)k}\}$,
\[
\sqrt{\frac{n-1}{2}}\Biggl(\frac{2}{n-1}\sum_{k=1}^{(n-1)/2}X_{(j:m)k} - \mu_{(j:m)}\Biggr) \xrightarrow{d} N\bigl(0,\sigma_{(j:m)}^2\bigr),
\]
\[
\sqrt{\frac{n+1}{2}}\Biggl(\frac{2}{n+1}\sum_{k=1}^{(n+1)/2}X_{(m-j+1:m)k} - \mu_{(m-j+1:m)}\Biggr) \xrightarrow{d} N\bigl(0,\sigma_{(m-j+1:m)}^2\bigr).
\]
As $n\to\infty$, $\sqrt{n/(n-1)}\to1$ and $\sqrt{n/(n+1)}\to1$. By Slutsky's theorem,
\begin{align}\label{eq:no_exact_normality}
\sqrt{n}\bigl(\hat\mu_j(n)-\mu\bigr) \xrightarrow{d} N\Bigl(0,\frac{1}{2}\bigl(\sigma_{(j:m)}^2 + \sigma_{(m-j+1:m)}^2\bigr)\Bigr).
\end{align}
For symmetric distributions, $\sigma_{(j:m)}^2 = \sigma_{(m-j+1:m)}^2$, hence the asymptotic variance simplifies to $\sigma_{(j:m)}^2$.

\noindent\textbf{Case 2: $n$ even.} Then $r_j = r_{m-j+1} = n/2$. A similar decomposition yields
\[
\sqrt{n}\bigl(\hat\mu_j(n)-\mu\bigr) = \frac{\sqrt{2}}{2}\Biggl[
\sqrt{\frac{n}{2}}\Biggl(\frac{2}{n}\sum_{k=1}^{n/2}X_{(j:m)k} - \mu_{(j:m)}\Biggr)
+ \sqrt{\frac{n}{2}}\Biggl(\frac{2}{n}\sum_{k=1}^{n/2}X_{(m-j+1:m)k} - \mu_{(m-j+1:m)}\Biggr)
\Biggr].
\]
Applying the CLT to each term and using symmetry again gives the same asymptotic distribution $N(0,\sigma_{(j:m)}^2)$. 
\end{proof}
\begin{theorem}[Unbiased estimator of $\sigma_{(j:m)}^2$]\label{thm:unbiased_j}
Define the sample variance of the measurements from rank $j$:
\[
\widehat{\sigma_{(j:m)}^2} = \frac{1}{r_j-1}\sum_{k=1}^{r_j}\bigl(X_{(j:m)k} - \bar{X}_{(j:m)}\bigr)^2,\quad 
\bar{X}_{(j:m)} = \frac{1}{r_j}\sum_{k=1}^{r_j}X_{(j:m)k}.
\]
Then $\operatorname{E}\bigl(\widehat{\sigma_{(j:m)}^2}\bigr) = \sigma_{(j:m)}^2$, i.e., it is unbiased.
\end{theorem}
\begin{proof}
The observations $X_{(j:m)1},\dots,X_{(j:m)r_j}$ are IID from the distribution of the $j$-th order statistic. The standard sample variance formula is unbiased for the population variance of an IID sample. Hence the result follows. 
\end{proof}
\begin{remark}
Although the measurements from rank $j$ and rank $m-j+1$ are independent, we only use the $r_j$ observations to estimate $\sigma_{(j:m)}^2$ because both order statistics have the same variance by symmetry. This provides a simple unbiased estimator.
\end{remark}
\begin{corollary}\label{cor:varhat_j}
Under the conditions of Theorem~\ref{thm:unbiased_j},
\[
\widehat{\operatorname{Var}}\bigl(\hat\mu_j(n)\bigr) = \frac{\widehat{\sigma_{(j:m)}^2}}{n}
\]
is an unbiased estimator of $\operatorname{Var}(\hat\mu_j(n))$ and is consistent for $\sigma_{(j:m)}^2/n$.
\end{corollary}
\begin{proof}
Unbiasedness follows directly from Theorem~\ref{thm:unbiased_j} and the expression for $\operatorname{Var}(\hat\mu_j(n))$ in Lemma~\ref{lem:case1} (the factor $n^2/(n^2-1)$ for odd $n$ tends to $1$, so the asymptotic variance is $\sigma_{(j:m)}^2/n$). Consistency holds because $\widehat{\sigma_{(j:m)}^2} \xrightarrow{P} \sigma_{(j:m)}^2$ by the weak law of large numbers.
\end{proof}
\begin{theorem}[ACI for Case I]\label{thm:ACI_j}
For $\alpha\in(0,1)$, an asymptotic $100(1-\alpha)\%$ confidence interval for $\mu$ based on $\hat\mu_j(n)$ is
\[
\left[ \hat\mu_j(n) - z_{\alpha/2}\sqrt{\widehat{\operatorname{Var}}\bigl(\hat\mu_j(n)\bigr)},\;
\hat\mu_j(n) + z_{\alpha/2}\sqrt{\widehat{\operatorname{Var}}\bigl(\hat\mu_j(n)\bigr)} \right],
\]
where $z_{\alpha/2}$ denotes the upper $\alpha/2$ quantile of $N(0,1)$. The length of this interval is
\[
L_{\hat\mu_j(n)} = 2z_{\alpha/2}\sqrt{\widehat{\operatorname{Var}}\bigl(\hat\mu_j(n)\bigr)}.
\]
\end{theorem}

\begin{proof}
From Theorem~\ref{thm:normality_j} and Corollary~\ref{cor:varhat_j}, Slutsky's theorem gives
\[
\frac{\hat\mu_j(n)-\mu}{\sqrt{\widehat{\operatorname{Var}}(\hat\mu_j(n))}} \xrightarrow{d} N(0,1).
\]
Hence the coverage probability converges to $1-\alpha$. 
\end{proof}
\subsection{Case II: Only the median rank}

Under Lemma~\ref{lem:case2}, the optimal allocation places all $n$ measurements on the median rank $M$ (when $m$ is odd). The BLUE is simply the sample mean of the measured medians:
\[
\hat\mu_M(n) = \frac1n\sum_{k=1}^{n}X_{(M:m)k}.
\]
\begin{theorem}[Consistency of $\hat\mu_M(n)$]\label{thm:consistency_M}
As $n\to\infty$, $\hat\mu_M(n)$ converges in probability to $\mu$:
\[
\hat\mu_M(n) \xrightarrow{P} \mu.
\]
\end{theorem}
\begin{proof}
The observations $X_{(M:m)1},\dots,X_{(M:m)n}$ are IID with mean $\mu$ (by symmetry) and finite variance $\sigma_{(M:m)}^2$. By the weak law of large numbers, the sample mean converges in probability to $\mu$. 
\end{proof}
\begin{theorem}[Asymptotic normality of $\hat\mu_M(n)$]\label{thm:normality_M}
As $n\to\infty$,
\[
\sqrt{n}\,\bigl(\hat\mu_M(n) - \mu\bigr) \xrightarrow{d} N\bigl(0,\sigma_{(M:m)}^2\bigr).
\]
\end{theorem}
\begin{proof}
Since $\{X_{(M:m)k}\}$ are IID with variance $\sigma_{(M:m)}^2$, the classical CLT directly gives the result.
\end{proof}
\begin{theorem}[Unbiased estimator of $\sigma_{(M:m)}^2$]\label{thm:unbiased_M}
Let
\[
\widehat{\sigma_{(M:m)}^2} = \frac{1}{n-1}\sum_{k=1}^{n}\bigl(X_{(M:m)k} - \bar{X}_{(M:m)}\bigr)^2,\quad 
\bar{X}_{(M:m)} = \frac1n\sum_{k=1}^{n}X_{(M:m)k}.
\]
Then $\operatorname{E}\bigl(\widehat{\sigma_{(M:m)}^2}\bigr) = \sigma_{(M:m)}^2$.
\end{theorem}
\begin{proof}
The sample variance of IID observations is unbiased.
\end{proof}
\begin{corollary}\label{cor:varhat_M} Under the conditions of Theorem~\ref{thm:unbiased_M},
\[\widehat{\operatorname{Var}}\bigl(\hat\mu_M(n)\bigr) = \frac{\widehat{\sigma_{(M:m)}^2}}{n}\]
is an unbiased and consistent estimator for $\operatorname{Var}(\hat\mu_M(n))$.
\end{corollary}
\begin{theorem}[ACI for Case II]\label{thm:ACI_M}
An asymptotic $100(1-\alpha)\%$ confidence interval for $\mu$ based on $\hat\mu_M(n)$ is
\[
\left[ \hat\mu_M(n) - z_{\alpha/2}\sqrt{\widehat{\operatorname{Var}}\bigl(\hat\mu_M(n)\bigr)},\;
\hat\mu_M(n) + z_{\alpha/2}\sqrt{\widehat{\operatorname{Var}}\bigl(\hat\mu_M(n)\bigr)} \right],
\]
with length $L_{\hat\mu_M(n)} = 2z_{\alpha/2}\sqrt{\widehat{\operatorname{Var}}(\hat\mu_M(n))}$.
\end{theorem}
\begin{proof}
From Theorem~\ref{thm:normality_M} and Corollary~\ref{cor:varhat_M}, Slutsky's theorem implies
\[
\frac{\hat\mu_M(n)-\mu}{\sqrt{\widehat{\operatorname{Var}}(\hat\mu_M(n))}} \xrightarrow{d} N(0,1),
\]
so the coverage probability tends to $1-\alpha$.
\end{proof}
\subsection{Case III: Mixed allocation}

When $n$ and $m$ are both odd and $\frac{n-1}{n}\sigma_{(M:m)}^2 < \sigma_{(j:m)}^2 < \sigma_{(M:m)}^2$, the optimal allocation (Lemma~\ref{lem:case3}) is $r_j = r_{m-j+1} = (n-1)/2$, $r_M = 1$. The BLUE is a weighted average:
\[
\hat\mu_{\text{mix}} = W\hat\mu_j(n-1) + (1-W)\hat\mu_M(1),
\]
where the weight is
\[
W =\left(\frac{n-1}{\sigma_{(j:m)}^2}\right)\left(\frac{n-1}{\sigma_{(j:m)}^2 }+\frac{1}{\sigma_{(M:m)}^2}\right)^{-1}.
\]
\begin{theorem}[Consistency of $\hat\mu_{\text{mix}}$]\label{thm:consistency_mix}
As $n\to\infty$, $\hat\mu_{\text{mix}} \xrightarrow{P} \mu$.
\end{theorem}
\begin{proof}
Both $\hat\mu_j(n-1)$ and $\hat\mu_M(1)$ are unbiased for $\mu$. Their variances are $\operatorname{Var}(\hat\mu_j(n-1)) = O(1/n)$ and $\operatorname{Var}(\hat\mu_M(1)) = \sigma_{(M:m)}^2 = O(1)$. The weight $W$ satisfies
\[
W = 1 - \frac{1/\sigma_{(M:m)}^2}{(n-1)/\sigma_{(j:m)}^2 + 1/\sigma_{(M:m)}^2} = 1 - O(1/n).
\]
Hence $W \to 1$ and $(1-W) \to 0$. Moreover,
\[
\hat\mu_{\text{mix}} - \mu = W(\hat\mu_j(n-1)-\mu) + (1-W)(X_{(M:m)1}-\mu).
\]
Since $\hat\mu_j(n-1)-\mu = O_P(1/\sqrt{n})$ and $X_{(M:m)1}-\mu = O_P(1)$, the second term is $O_P(1/n)$, which is negligible. Therefore $\hat\mu_{\text{mix}} - \mu = O_P(1/\sqrt{n})$, and consistency follows. 
\end{proof}
\begin{theorem}[Asymptotic normality of $\hat\mu_{\text{mix}}$]\label{thm:normality_mix}
As $n\to\infty$,
\[
\sqrt{n}\,\bigl(\hat\mu_{\text{mix}} - \mu\bigr) \xrightarrow{d} N\bigl(0,\sigma_{(j:m)}^2\bigr).
\]
\end{theorem}
\begin{proof}
Write $\hat\mu_{\text{mix}} = W\hat\mu_j(n-1) + (1-W)X_{(M:m)1}$. Since $W = 1 - O(1/n)$,
\[
\sqrt{n}(\hat\mu_{\text{mix}}-\mu) = W\sqrt{n}(\hat\mu_j(n-1)-\mu) + \sqrt{n}(1-W)(X_{(M:m)1}-\mu).
\]
The first term: $\sqrt{n}(\hat\mu_j(n-1)-\mu) = \frac{\sqrt{n}}{\sqrt{n-1}}\sqrt{n-1}(\hat\mu_j(n-1)-\mu) \xrightarrow{d} N(0,\sigma_{(j:m)}^2)$ because $\sqrt{n/(n-1)}\to 1$ and Theorem~\ref{thm:normality_j} applies. The second term: $\sqrt{n}(1-W) = \sqrt{n}\cdot O(1/n) = O(1/\sqrt{n}) \to 0$, and $X_{(M:m)1}-\mu = O_P(1)$, so the product converges in probability to $0$. Slutsky's theorem then gives the result. 
\end{proof}
For variance estimation, we use the same $\widehat{\sigma_{(j:m)}^2}$ as in Theorem~\ref{thm:unbiased_j} based on the $(n-1)/2$ observations from rank $j$.
\begin{corollary}\label{cor:varhat_mix} Under the above mentioned conditions,
\[
\widehat{\operatorname{Var}}(\hat\mu_{\text{mix}}) = \frac{\widehat{\sigma_{(j:m)}^2}}{n}
\]
is a consistent estimator of the asymptotic variance.
\end{corollary}
\begin{theorem}[ACI for Case III]\label{thm:ACI_mix}
An asymptotic $100(1-\alpha)\%$ confidence interval for $\mu$ based on $\hat\mu_{\text{mix}}$ is
\[
\left[ \hat\mu_{\text{mix}} - z_{\alpha/2}\sqrt{\widehat{\operatorname{Var}}(\hat\mu_{\text{mix}})},\;
\hat\mu_{\text{mix}} + z_{\alpha/2}\sqrt{\widehat{\operatorname{Var}}(\hat\mu_{\text{mix}})} \right],
\]
with length $L_{\hat\mu_{\text{mix}}} = 2z_{\alpha/2}\sqrt{\widehat{\operatorname{Var}}(\hat\mu_{\text{mix}})}$.
\end{theorem}
\begin{proof}
From Theorem~\ref{thm:normality_mix} and Corollary~\ref{cor:varhat_mix}, the ratio $(\hat\mu_{\text{mix}}-\mu)/\sqrt{\widehat{\operatorname{Var}}(\hat\mu_{\text{mix}})}$ converges in distribution to $N(0,1)$. Hence the interval has asymptotic coverage $1-\alpha$. 
\end{proof}

\begin{remark}
	In all three cases, the asymptotic variance of the BLUE under optimal allocation is $\sigma_{(j:m)}^2/n$, where $j$ is the rank with the smallest variance among the first $M$ ranks (or the median rank when it is optimal). This is strictly smaller than the SRSD variance $\sigma^2/n$ because $\sigma_{(j:m)}^2 \le \sigma_{(M:m)}^2 < \sigma^2$ for symmetric non‑degenerate distributions. Hence the proposed ACIs are asymptotically more efficient than those based on SRSD.
\end{remark}
Note that the unbiasedness of estimators of the population mean $\mu$ in Section 3 depend on symmetry of the underlying distribution and perfect ranking. If symmetry of the underlying distribution or perfect ranking fails, then the expected value of the proposed estimators need not equal $\mu$.

\section{Evaluate the efficiency of OARSSD compared to SRSD}
\label{sec:sim_SRS}

In this section we compare the lengths and coverage probabilities of the ACIs obtained under OARSSD with those under SRSD for two representative symmetric distributions: the normal distribution $N(0,1)$ and the uniform distribution $U(0,1)$. All simulations are based on $10{,}000$ independent replications. The nominal confidence level is set to $1-\alpha = 0.95$ (i.e., $\alpha=0.05$, $z_{\alpha/2}=1.96$). We consider set sizes $m=2,3,4,5,6,7$ and total sample sizes $n=60$ and $n=121$. The length of the ACI under SRSD is given by the well‑known formula; under OARSSD it is given by the formulas derived in Section~3 for each case. The allocation vectors $(r_1,\dots,r_m)$ follow the optimal schemes described in Lemmas~\ref{lem:case1}–\ref{lem:case3}.

\begin{figure}[htbp]
\centering
\includegraphics[width=1\textwidth]{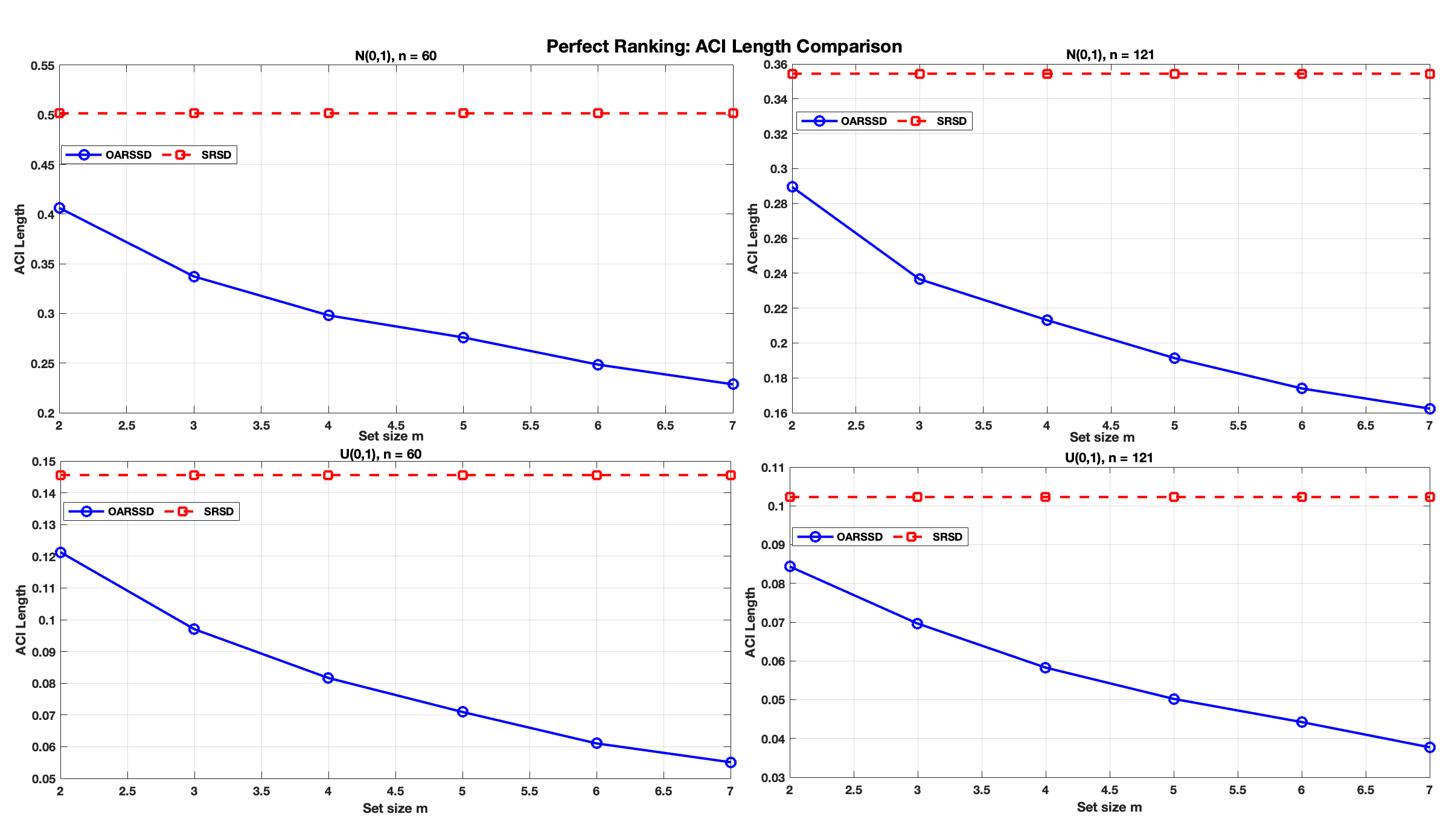}
\caption{ACI lengths of OARSSD vs SRSD for $N(0,1)$ and $U(0,1)$.}
\label{Fig1}
\end{figure}

\begin{figure}[htbp]
\centering
\includegraphics[width=1\textwidth]{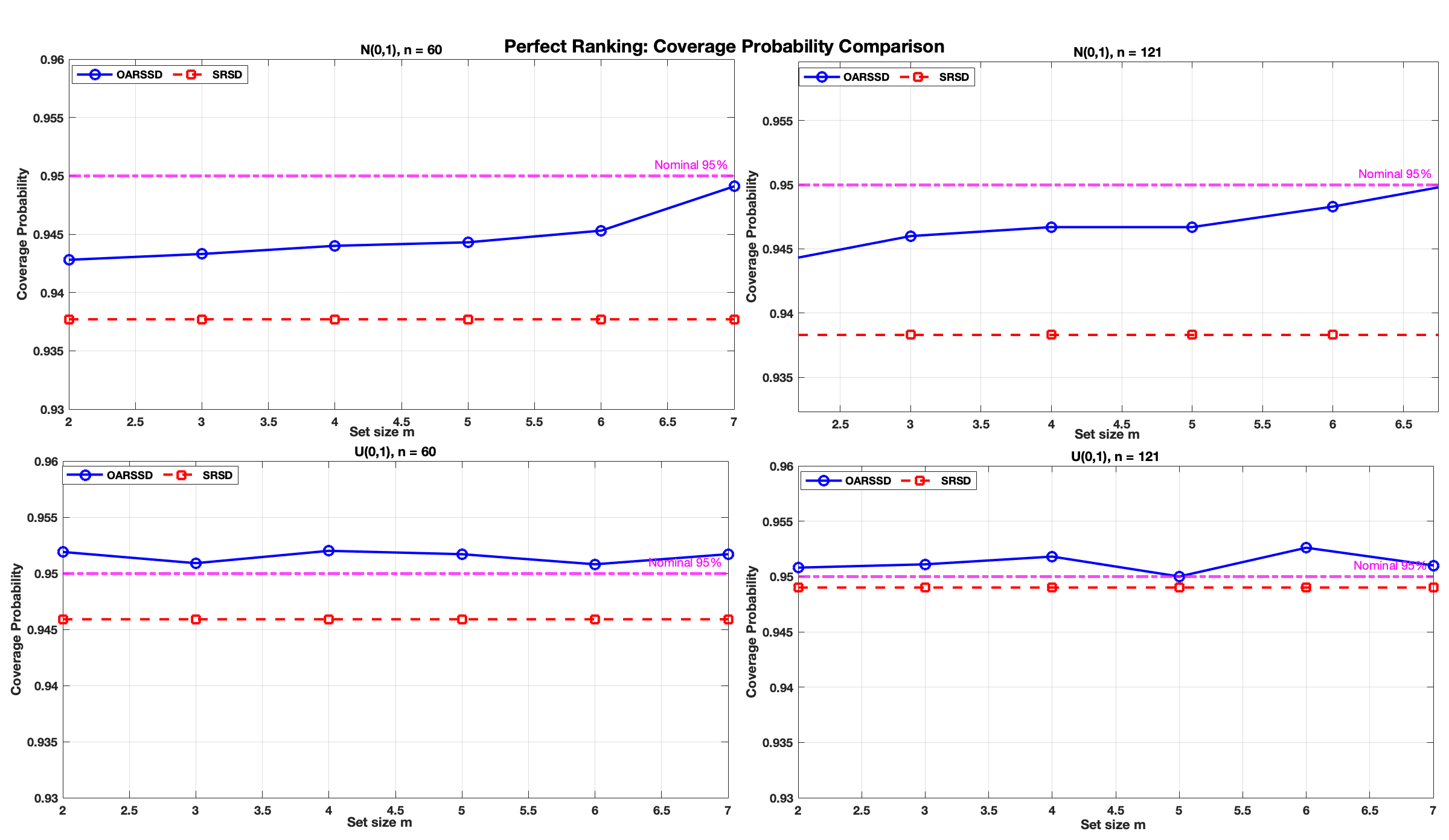}
\caption{Coverage probabilities of OARSSD vs SRSD for $N(0,1)$ and $U(0,1)$. The nominal $95\%$ level is indicated.}
\label{Fig2}
\end{figure}

\begin{example}[Normal distribution $N(0,1)$]
Tables~\ref{tab:length_compare} and~\ref{tab:cov_compare} (left panels) report the simulated lengths and coverage probabilities, respectively, for the normal distribution. Figures~\ref{Fig1} and~\ref{Fig2} illustrate the numerical results. For every combination of $m$ and $n$, the ACI length under OARSSD is substantially smaller than that under SRSD. The relative reduction increases with $m$; for example, when $n=60$ and $m=7$, the length under optimal allocation is only about $45.6\%$ of the SRSD length. The coverage probabilities show that OARSSD intervals are consistently closer to the nominal $95\%$ level than SRSD intervals. In many cases the coverage under OARSSD is within $0.5\%$ of $0.95$, while SRSD tends to be slightly conservative (coverage around $0.938$).
\end{example}

\begin{example}[Uniform distribution $U(0,1)$]
Tables~\ref{tab:length_compare} and~\ref{tab:cov_compare} (right panels) present the simulated lengths and coverage probabilities, respectively, for the uniform distribution. Figures~\ref{Fig1} and~\ref{Fig2} illustrate the numerical results. The ACI length reductions are even more pronounced: for $n=60$, $m=7$, the OARSSD length is about $37.9\%$ of the SRSD length. Coverage probabilities again favour OARSSD, with values very close to $0.95$ (e.g., $0.9519$ for $n=60$, $m=2$) compared to SRSD coverage of $0.9459$.
\end{example}

\begin{remark}
The numerical evidence confirms that the proposed ACIs based on OARSSD are superior to SRSD in two important respects: 
\begin{itemize}
\item \textbf{Shorter intervals:} The length reduction ranges from about $19\%$ (for $m=2$, $n=60$) to over $54\%$ (for $m=7$, $n=60$) for the normal distribution, and is even larger for the uniform distribution.
\item \textbf{Better coverage:} The coverage probability is closer to the nominal level, indicating that the asymptotic approximation works well even for moderate sample sizes.
\end{itemize}
These gains are achieved without increasing the sample size, simply by optimally allocating the RSSD measurements according to the symmetry of the underlying distribution.
\end{remark}

\begin{table}[htbp]
\centering
\caption{Lengths of the ACIs under SRSD and OARSSD for $N(0,1)$ and $U(0,1)$.}
\label{tab:length_compare}
\begin{tabular}{c c l c c|c c l c c}
\hline
\multicolumn{5}{c|}{$N(0,1)$} & \multicolumn{5}{c}{$U(0,1)$} \\
\cline{1-5} \cline{6-10}
$n$ & $m$ & $(r_1,\dots,r_m)$ & $L_{\text{SRSD}}$ & $L_{\text{OARSSD}}$ & $n$ & $m$ & $(r_1,\dots,r_m)$ & $L_{\text{SRSD}}$ & $L_{\text{OARSSD}}$ \\
\hline
60 & 2 & (30,30) & 0.50154 & 0.40637 & 60 & 2 & (30,30) & 0.14557 & 0.12129 \\
   & 3 & (0,60,0) & 0.50154 & 0.33725 &    & 3 & (30,0,30) & 0.14557 & 0.09701 \\
   & 4 & (0,30,30,0) & 0.50154 & 0.29804 &    & 4 & (30,0,0,30) & 0.14557 & 0.08165 \\
   & 5 & (0,0,60,0,0) & 0.50154 & 0.27581 &    & 5 & (30,0,0,0,30) & 0.14557 & 0.07094 \\
   & 6 & (0,0,30,30,0,0) & 0.50154 & 0.24846 &    & 6 & (30,0,0,0,0,30) & 0.14557 & 0.06104 \\
   & 7 & (0,0,0,60,0,0,0) & 0.50154 & 0.22862 &    & 7 & (30,0,0,0,0,0,30) & 0.14557 & 0.05512 \\
\hline
121 & 2 & (60,61) & 0.35443 & 0.28949 & 121 & 2 & (60,61) & 0.10227 & 0.08435 \\
   & 3 & (0,121,0) & 0.35443 & 0.23654 &    & 3 & (60,0,61) & 0.10227 & 0.06963 \\
   & 4 & (0,60,61,0) & 0.35443 & 0.21310 &    & 4 & (60,0,0,61) & 0.10227 & 0.05827 \\
   & 5 & (0,0,121,0,0) & 0.35443 & 0.19131 &    & 5 & (60,0,0,0,61) & 0.10227 & 0.05021 \\
   & 6 & (0,0,60,61,0,0) & 0.35443 & 0.17390 &    & 6 & (60,0,0,0,0,61) & 0.10227 & 0.04423 \\
   & 7 & (0,0,0,121,0,0,0) & 0.35443 & 0.16238 &    & 7 & (60,0,0,0,0,0,61) & 0.10227 & 0.03773 \\
\hline
\end{tabular}
\end{table}

\begin{table}[htbp]
\centering
\caption{Coverage probabilities (nominal $95\%$) under SRSD and OARSSD for $N(0,1)$ and $U(0,1)$.}
\label{tab:cov_compare}
\begin{tabular}{c c l c c|c c l c c}
\hline
\multicolumn{5}{c|}{$N(0,1)$} & \multicolumn{5}{c}{$U(0,1)$} \\
\cline{1-5} \cline{6-10}
$n$ & $m$ & $(r_1,\dots,r_m)$ & $P_{\text{SRSD}}$ & $P_{\text{OARSSD}}$ & $n$ & $m$ & $(r_1,\dots,r_m)$ & $P_{\text{SRSD}}$ & $P_{\text{OARSSD}}$ \\
\hline
60 & 2 & (30,30) & 0.9377 & 0.9428 & 60 & 2 & (30,30) & 0.9459 & 0.9519 \\
   & 3 & (0,60,0) & 0.9377 & 0.9433 &    & 3 & (30,0,30) & 0.9459 & 0.9509 \\
   & 4 & (0,30,30,0) & 0.9377 & 0.9440 &    & 4 & (30,0,0,30) & 0.9459 & 0.9520 \\
   & 5 & (0,0,60,0,0) & 0.9377 & 0.9443 &    & 5 & (30,0,0,0,30) & 0.9459 & 0.9517 \\
   & 6 & (0,0,30,30,0,0) & 0.9377 & 0.9453 &    & 6 & (30,0,0,0,0,30) & 0.9459 & 0.9508 \\
   & 7 & (0,0,0,60,0,0,0) & 0.9377 & 0.9491 &    & 7 & (30,0,0,0,0,0,30) & 0.9459 & 0.9517 \\
\hline
121 & 2 & (60,61) & 0.9383 & 0.9439 & 121 & 2 & (60,61) & 0.9490 & 0.9508 \\
   & 3 & (0,121,0) & 0.9383 & 0.9460 &    & 3 & (60,0,61) & 0.9490 & 0.9511 \\
   & 4 & (0,60,61,0) & 0.9383 & 0.9467 &    & 4 & (60,0,0,61) & 0.9490 & 0.9518 \\
   & 5 & (0,0,121,0,0) & 0.9383 & 0.9467 &    & 5 & (60,0,0,0,61) & 0.9490 & 0.9500 \\
   & 6 & (0,0,60,61,0,0) & 0.9383 & 0.9483 &    & 6 & (60,0,0,0,0,61) & 0.9490 & 0.9526 \\
   & 7 & (0,0,0,121,0,0,0) & 0.9383 & 0.9503 &    & 7 & (60,0,0,0,0,0,61) & 0.9490 & 0.9510 \\
\hline
\end{tabular}
\end{table}

\newpage
\section{Evaluate the performance of OARSSD compared to BRSSD}
\label{sec:sim_BRSS}

In this section we compare the performance of the proposed ACIs under OARSSD with those under BRSSD, where all $r_i$ are equal. For a fair comparison, we keep the same total sample size $n$ in both designs. For BRSSD, we set the number of cycles $r = n/m$ (rounded to an integer where necessary). Specifically, we consider $r = 30$ and $r = 37$ cycles, which correspond to total sample sizes $n = m \times r$ that vary with $m$. OARSSD uses the same total $n$ as the corresponding BRSSD for each $(m,r)$ combination. The same normal and uniform distributions as in Section~4 are used, with $10{,}000$ replications and nominal confidence level $95\%$.

\begin{figure}[htbp]
\centering
\includegraphics[width=1\textwidth]{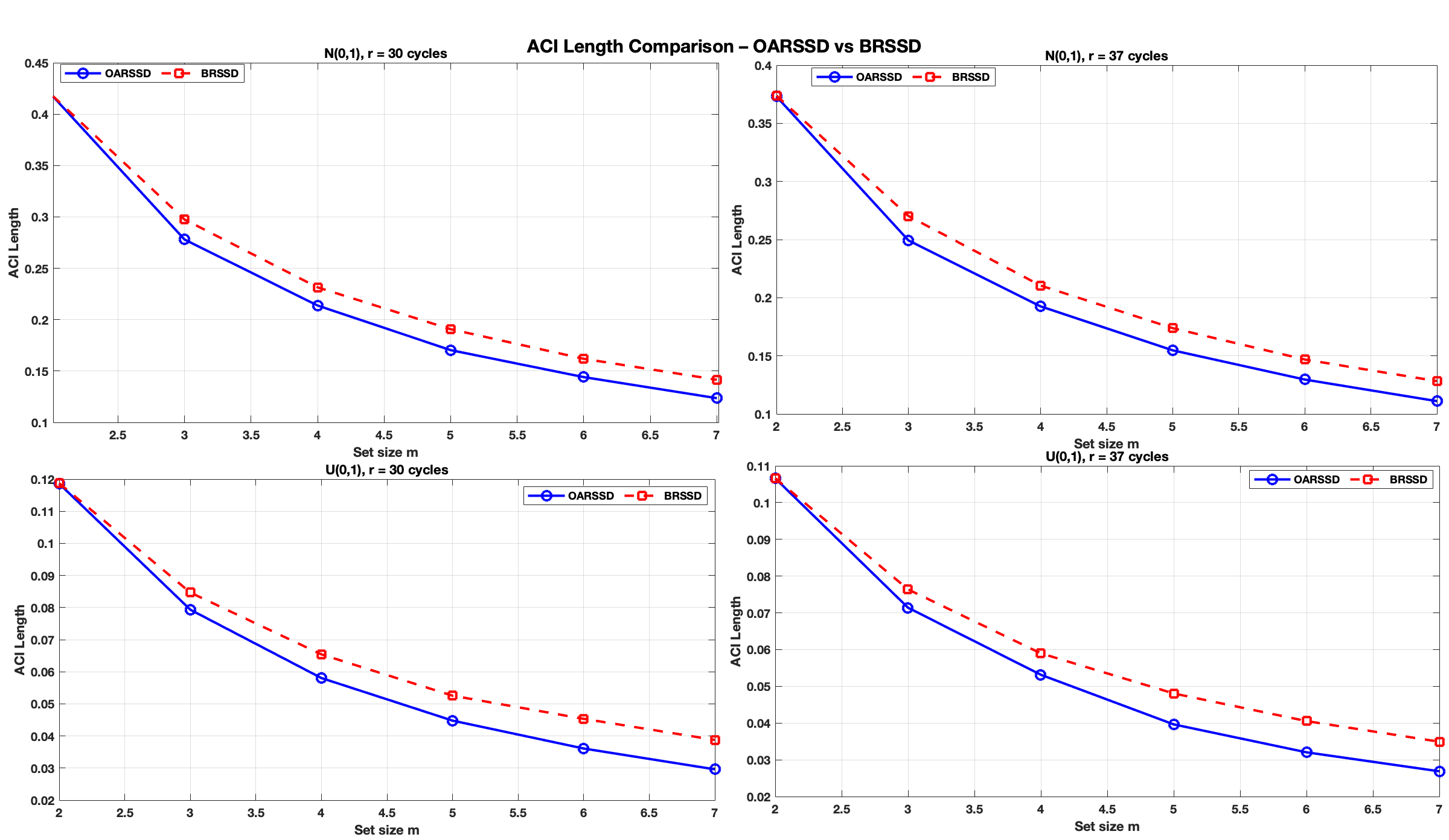}
\caption{ACI lengths of OARSSD vs BRSSD for $N(0,1)$ and $U(0,1)$.}
\label{fig:lengths_BRSS}
\end{figure}

\begin{figure}[htbp]
\centering
\includegraphics[width=1\textwidth]{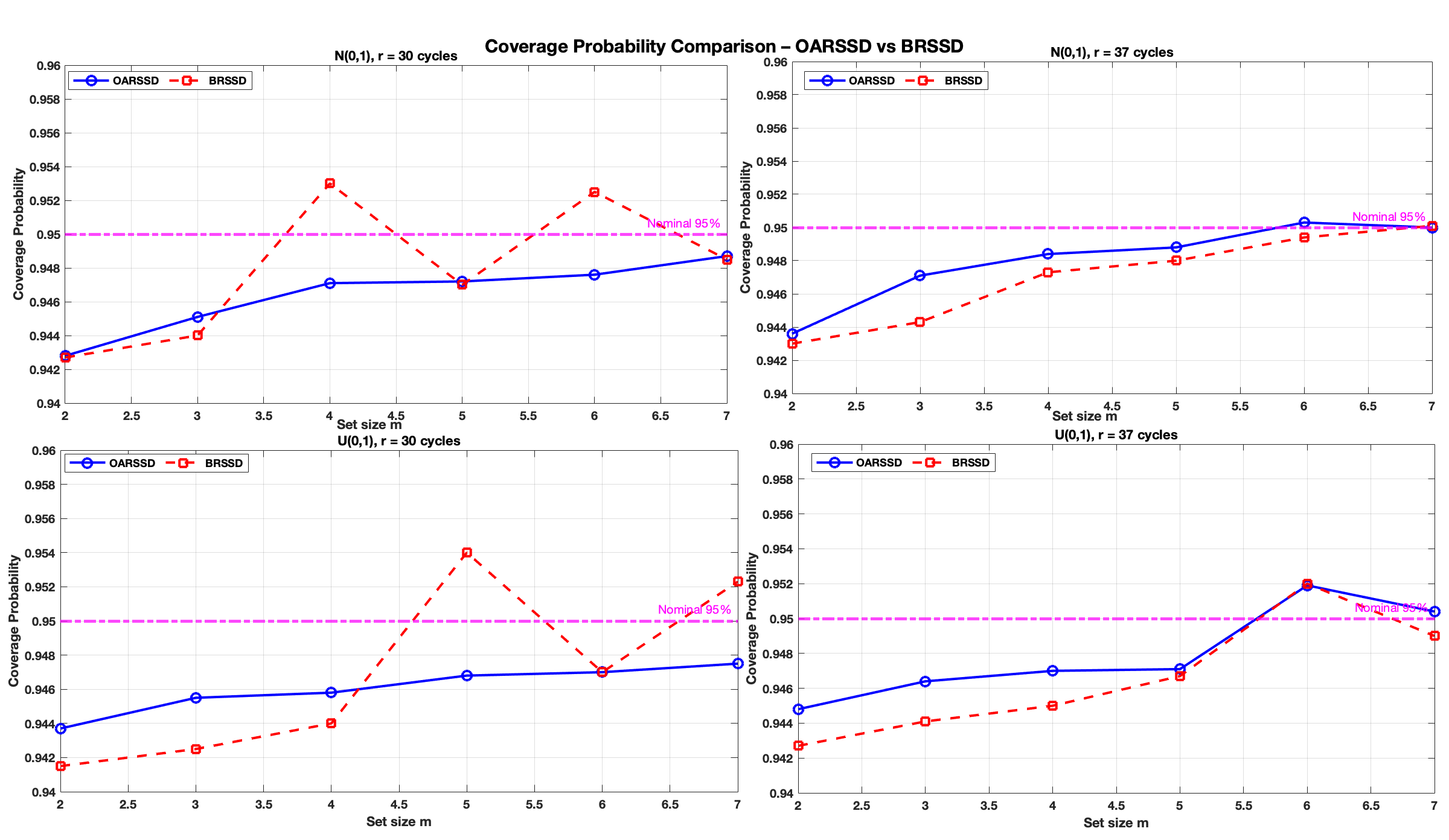}
\caption{Coverage probabilities of OARSSD vs BRSSD for $N(0,1)$ and $U(0,1)$. The nominal $95\%$ level is indicated.}
\label{fig:coverage_BRSS}
\end{figure}

\begin{example}[Normal distribution $N(0,1)$]
Tables~\ref{tab:length_BRSS_compare} and~\ref{tab:cov_BRSS_compare} (left panels) report the simulated lengths and coverage probabilities, respectively, for the normal distribution. Figures~\ref{fig:lengths_BRSS} and~\ref{fig:coverage_BRSS} illustrate the numerical results. For the normal distribution, the following observations can be made:
\begin{itemize}
\item When $m=2$, the lengths under OARSSD and BRSSD are almost identical, as expected because with two ranks the optimal allocation reduces to balanced allocation for symmetric distributions.
\item For $m \ge 3$, OARSSD yields consistently shorter intervals than BRSSD. The relative improvement increases with $m$; for $m=7$ and $r=30$, the OARSSD length is about $12.7\%$ shorter than that of BRSSD.
\item Coverage probabilities under OARSSD are generally closer to the nominal $95\%$ level. For example, at $m=4$, $r=30$, BRSSD over‑covers ($0.9530$) while OARSSD gives $0.9471$. At $m=7$, $r=37$, both methods are near $0.95$, but OARSSD ($0.9500$) is slightly more accurate than BRSSD ($0.9501$).
\end{itemize}
\end{example}

\begin{example}[Uniform distribution $U(0,1)$]
Tables~\ref{tab:length_BRSS_compare} and~\ref{tab:cov_BRSS_compare} (right panels) present the simulated lengths and coverage probabilities, respectively, for the uniform distribution. Figures~\ref{fig:lengths_BRSS} and~\ref{fig:coverage_BRSS} illustrate the numerical results. For the uniform distribution, the gains are even more pronounced:
\begin{itemize}
\item The length reduction with OARSSD is larger, e.g., for $m=7$, $r=30$, the OARSSD length ($0.02961$) is about $23.6\%$ shorter than BRSSD ($0.03877$). This is because order statistic variances decrease more rapidly for the uniform distribution.
\item Coverage probabilities: OARSSD corrects the under‑coverage observed in some BRSSD cases. For $m=2$, $r=30$, BRSSD gives $0.9415$ while OARSSD gives $0.9437$; for $m=5$, $r=30$, BRSSD over‑covers ($0.9540$) whereas OARSSD is $0.9468$. In most settings, OARSSD coverage is within $0.5\%$ of the nominal level.
\end{itemize}
\end{example}

\begin{remark}
The comparison with BRSSD demonstrates that optimal allocation not only produces shorter confidence intervals but also yields more accurate coverage probabilities. The improvements are particularly notable when the set size $m$ is large and the underlying distribution is uniform. These results confirm that exploiting symmetry through optimal allocation is beneficial even compared to the already efficient balanced RSS design.
\end{remark}

\begin{table}[htbp]
\centering
\caption{Lengths of the ACIs under BRSSD and OARSSD for $N(0,1)$ and $U(0,1)$.}
\label{tab:length_BRSS_compare}
\begin{tabular}{c c l c c|c c l c c}
\hline
\multicolumn{5}{c|}{$N(0,1)$} & \multicolumn{5}{c}{$U(0,1)$} \\
\cline{1-5} \cline{6-10}
$r$ & $m$ & $(r_1,\dots,r_m)$ & $L_{\text{BRSSD}}$ & $L_{\text{OARSSD}}$ & $r$ & $m$ & $(r_1,\dots,r_m)$ & $L_{\text{BRSSD}}$ & $L_{\text{OARSSD}}$ \\
\hline
30 & 2 & (30,30) & 0.41888 & 0.41885 & 30 & 2 & (30,30) & 0.11872 & 0.11859 \\
   & 3 & (0,90,0) & 0.29747 & 0.27800 &    & 3 & (45,0,45) & 0.08468 & 0.07934 \\
   & 4 & (0,60,60,0) & 0.23147 & 0.21375 &    & 4 & (60,0,0,60) & 0.06541 & 0.05804 \\
   & 5 & (0,0,150,0,0) & 0.19071 & 0.17034 &    & 5 & (75,0,0,0,75) & 0.05255 & 0.04478 \\
   & 6 & (0,0,90,90,0,0) & 0.16192 & 0.14409 &    & 6 & (90,0,0,0,0,90) & 0.04534 & 0.03609 \\
   & 7 & (0,0,0,210,0,0,0) & 0.14152 & 0.12359 &    & 7 & (105,0,0,0,0,0,105) & 0.03877 & 0.02961 \\
\hline
37 & 2 & (37,37) & 0.37385 & 0.37307 & 37 & 2 & (37,37) & 0.10665 & 0.10660 \\
   & 3 & (0,111,0) & 0.27021 & 0.24921 &    & 3 & (55,0,56) & 0.07639 & 0.07140 \\
   & 4 & (0,74,74,0) & 0.21045 & 0.19253 &    & 4 & (74,0,0,74) & 0.05898 & 0.05314 \\
   & 5 & (0,0,185,0,0) & 0.17381 & 0.15474 &    & 5 & (92,0,0,0,93) & 0.04806 & 0.03964 \\
   & 6 & (0,0,111,111,0,0) & 0.14682 & 0.12960 &    & 6 & (111,0,0,0,0,111) & 0.04054 & 0.03204 \\
   & 7 & (0,0,0,259,0,0,0) & 0.12827 & 0.11103 &    & 7 & (129,0,0,0,0,0,130) & 0.03492 & 0.02687 \\
\hline
\end{tabular}
\end{table}

\begin{table}[htbp]
\centering
\caption{Coverage probabilities (nominal $95\%$) under BRSSD and OARSSD for $N(0,1)$ and $U(0,1)$.}
\label{tab:cov_BRSS_compare}
\begin{tabular}{c c l c c|c c l c c}
\hline
\multicolumn{5}{c|}{$N(0,1)$} & \multicolumn{5}{c}{$U(0,1)$} \\
\cline{1-5} \cline{6-10}
$r$ & $m$ & $(r_1,\dots,r_m)$ & $P_{\text{BRSSD}}$ & $P_{\text{OARSSD}}$ & $r$ & $m$ & $(r_1,\dots,r_m)$ & $P_{\text{BRSSD}}$ & $P_{\text{OARSSD}}$ \\
\hline
30 & 2 & (30,30) & 0.9427 & 0.9428 & 30 & 2 & (30,30) & 0.9415 & 0.9437 \\
   & 3 & (0,90,0) & 0.9440 & 0.9451 &    & 3 & (45,0,45) & 0.9425 & 0.9455 \\
   & 4 & (0,60,60,0) & 0.9530 & 0.9471 &    & 4 & (60,0,0,60) & 0.9440 & 0.9458 \\
   & 5 & (0,0,150,0,0) & 0.9470 & 0.9472 &    & 5 & (75,0,0,0,75) & 0.9540 & 0.9468 \\
   & 6 & (0,0,90,90,0,0) & 0.9525 & 0.9476 &    & 6 & (90,0,0,0,0,90) & 0.9470 & 0.9470 \\
   & 7 & (0,0,0,210,0,0,0) & 0.9485 & 0.9487 &    & 7 & (105,0,0,0,0,0,105) & 0.9523 & 0.9475 \\
\hline
37 & 2 & (37,37) & 0.9430 & 0.9436 & 37 & 2 & (37,37) & 0.9427 & 0.9448 \\
   & 3 & (0,111,0) & 0.9443 & 0.9471 &    & 3 & (55,0,56) & 0.9441 & 0.9464 \\
   & 4 & (0,74,74,0) & 0.9473 & 0.9484 &    & 4 & (74,0,0,74) & 0.9450 & 0.9470 \\
   & 5 & (0,0,185,0,0) & 0.9480 & 0.9488 &    & 5 & (92,0,0,0,93) & 0.9467 & 0.9471 \\
   & 6 & (0,0,111,111,0,0) & 0.9494 & 0.9503 &    & 6 & (111,0,0,0,0,111) & 0.9520 & 0.9519 \\
   & 7 & (0,0,0,259,0,0,0) & 0.9501 & 0.9500 &    & 7 & (129,0,0,0,0,0,130) & 0.9490 & 0.9504 \\
\hline
\end{tabular}
\end{table}

\section{Evaluate the efficiency of imperfect OARSSD compared to SRSD}
\label{sec:imperfect_SRS}

In practice, ranking is rarely perfect. We adopt the Dell–Clutter imperfect ranking model \cite{4}, where the experimenter ranks units based on a fallible concomitant variable $Y = X + \varepsilon$ with $\varepsilon \sim N(0,\tau^2)$. The ranking accuracy is determined by the correlation coefficient $\rho  = \sqrt {\frac{{Var(X)}}{{Var(X) + {\tau ^2}}}} $. When ${\tau ^2}=0$, we have perfect ranking ($\rho = 1$); as ${\tau ^2}$ increases, $\rho$ decreases and ranking errors become more serious. We generate data under this model and then apply the same optimal allocation estimators as if ranking were perfect, reflecting a realistic scenario where the experimenter is unaware of or ignores ranking errors. 

We compare the performance of OARSSD (with imperfect ranking) to SRSD. The same normal and uniform distributions are used, with $n = 60, 121$, $m = 2,\dots,7$, $\alpha = 0.05$, and $\tau^2 = 0, 0.1, 0.25, 0.5, 0.75, 1$, corresponding to $\rho \approx 1.0000, 0.9535, 0.8944, 0.8165, 0.7559, 0.7071$ for $N(0,1)$ and $\rho \approx 1.0000, 0.6742, 0.5000, 0.3780, 0.3162, 0.2774$ for $U(0,1)$. All results are based on $10{,}000$ replications.

\begin{figure}[htbp]
\centering
\includegraphics[width=1\textwidth]{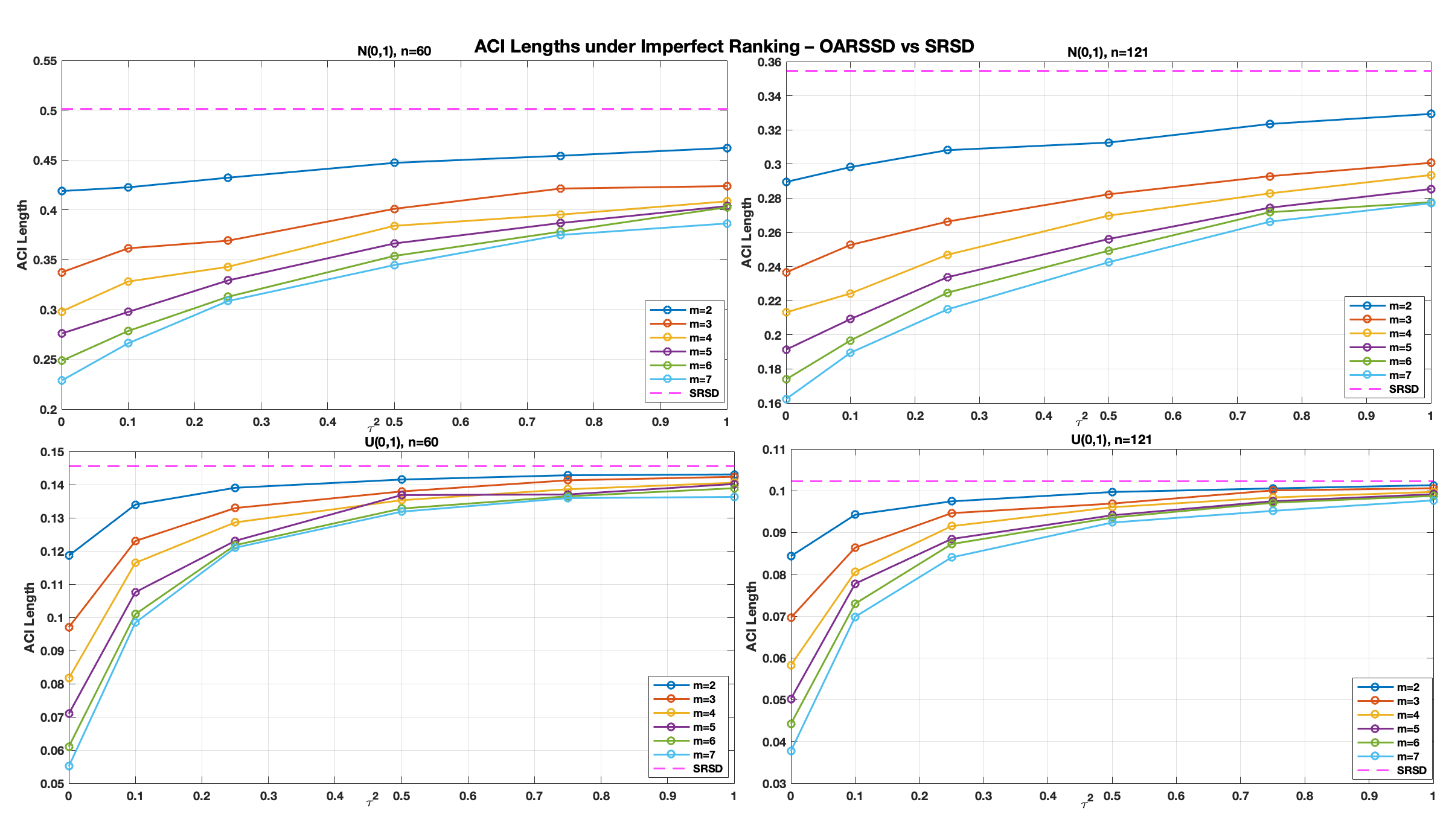}
\caption{Lengths of OARSSD (solid lines) vs SRSD (dashed lines) as functions of $\tau^2$ for $N(0,1)$ and $U(0,1)$.}
\label{fig:imperfect_lengths}
\end{figure}

\begin{figure}[htbp]
\centering
\includegraphics[width=1\textwidth]{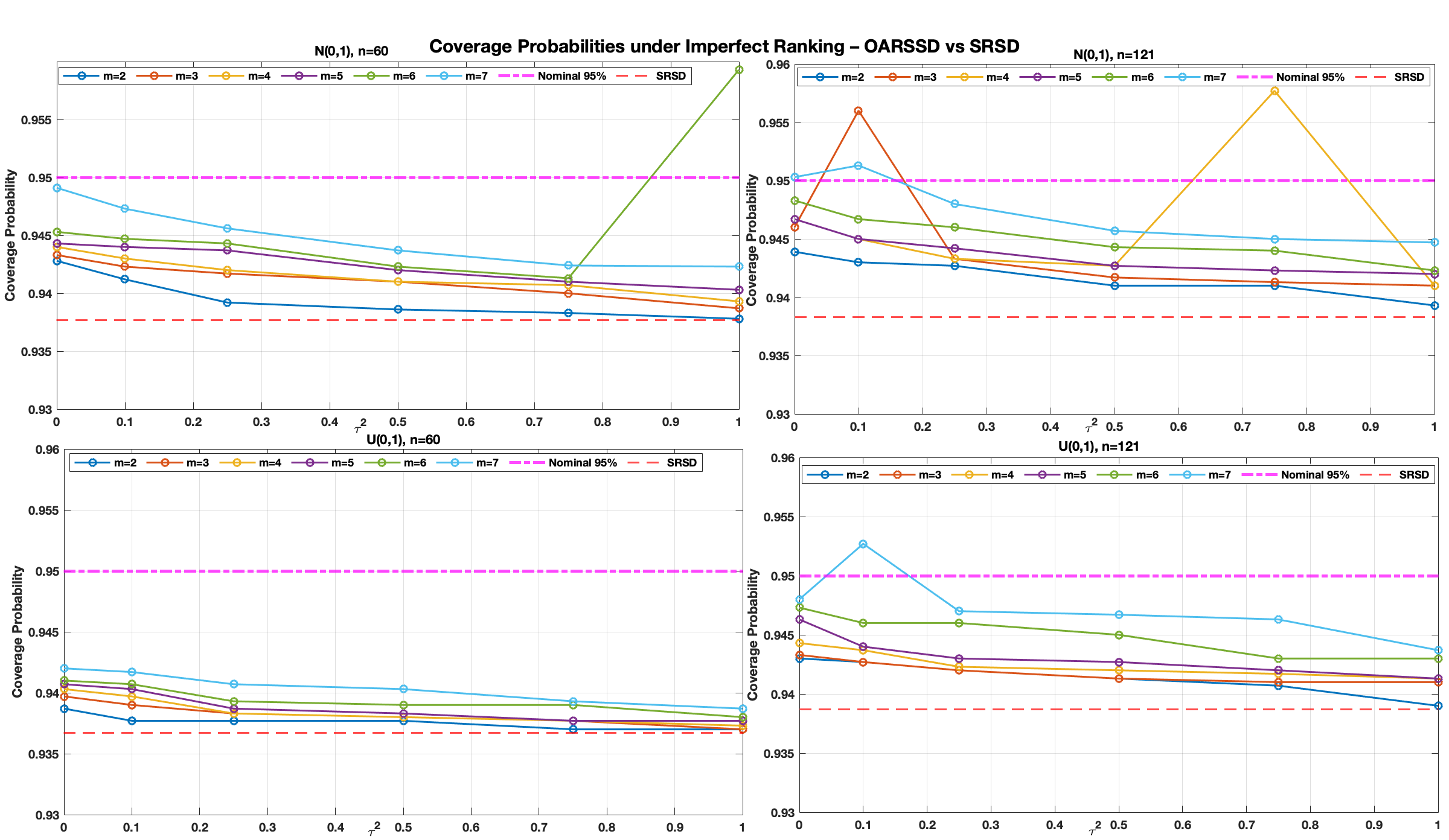}
\caption{Coverage probabilities of OARSSD (solid lines) vs SRSD (dashed lines) as functions of $\tau^2$. The nominal $95\%$ level is shown as a dashed line.}
\label{fig:imperfect_coverage}
\end{figure}

\begin{example}[Normal distribution $N(0,1)$]
Tables~\ref{tab:imperfect_length_combined} and~\ref{tab:imperfect_cov_combined} (left panels) report the simulated lengths and coverage probabilities, respectively, for the normal distribution. Figures~\ref{fig:imperfect_lengths} and~\ref{fig:imperfect_coverage} illustrate the numerical results. For the normal distribution, the following observations can be made:
\begin{itemize}
\item At $\rho \approx 1$ (perfect ranking), OARSSD lengths are much shorter than SRSD lengths, consistent with Section~4.
\item As $\rho$ decreases, OARSSD lengths increase monotonically, reflecting loss of ranking accuracy. However, even at the error level ($\rho \approx 0.7071$), OARSSD intervals remain shorter. For $n=60$, $m=7$, OARSSD length $0.38630$ vs SRSD $0.50154$ (a reduction of about $23\%$).
\item Larger set sizes $m$ continue to yield shorter intervals, even under ranking errors $\rho \approx 0.7071$.
\item Increasing $n$ from $60$ to $121$ reduces lengths for both methods, but OARSSD’s relative advantage persists.
\item At $\rho \approx 1$, OARSSD coverage is closer to the nominal $95\%$ than SRSD.
\item As $\rho$ decreases, OARSSD coverage decreases slightly but remains closer to $0.95$ than SRSD in almost all cases.
\item For larger $m$ and $n$, OARSSD coverage is stable and within $0.5\%$ of $0.95$ for most settings.
\item Even at $\rho \approx 1$, OARSSD coverage (e.g., $0.9423$ for $n=60$, $m=7$) is acceptable and often better than SRSD.
\end{itemize}
\end{example}

\begin{example}[Uniform distribution $U(0,1)$]
Tables~\ref{tab:imperfect_length_combined} and~\ref{tab:imperfect_cov_combined} (right panels) report the simulated lengths and coverage probabilities, respectively, for the uniform distribution. Figures~\ref{fig:imperfect_lengths} and~\ref{fig:imperfect_coverage} illustrate the numerical results. For the uniform distribution, the following observations can be made:
\begin{itemize}
\item The same patterns hold, with even greater length reductions due to faster decay of order statistic variances. For instance, at $n=60$, $m=7$, $\rho \approx 0.2774$, OARSSD length $0.13628$ vs SRSD $0.14557$ (a reduction of about $6.4\%$).
\item Coverage under OARSSD remains close to $0.95$ across all error levels.
\end{itemize}
\end{example}

\begin{remark}
When ranking is imperfect, the intervals remain shorter than SRS intervals and maintain coverage probabilities close to the nominal level. This makes OARSSD a practical tool for real‑world applications where perfect ranking cannot be guaranteed.
\end{remark}

\begin{table}[htbp]
\centering
\caption{Lengths of the ACIs under OARSSD (imperfect ranking) and SRSD for $N(0,1)$ and $U(0,1)$. Values in parentheses are SRSD lengths.}
\label{tab:imperfect_length_combined}
\scalebox{0.65}{\begin{tabular}{c c|c c c c c c|c c c c c c}
\hline
\multicolumn{2}{c|}{} & \multicolumn{6}{c|}{$N(0,1)$} & \multicolumn{6}{c}{$U(0,1)$} \\
\cline{3-14}
$n$ & $m$ & $\rho \approx 1.0000$ & $0.9535$ & $0.8944$ & $0.8165$ & $0.7559$ & $0.7071$ & $\rho \approx 1.0000$ & $0.6742$ & $0.5000$ & $0.3780$ & $0.3162$ & $0.2774$ \\
\hline
60 & 2 & 0.41885 (0.50154) & 0.42256 & 0.43223 & 0.44715 & 0.45425 & 0.46211 & 0.11859 (0.14557) & 0.13396 & 0.13903 & 0.14151 & 0.14281 & 0.14305 \\
   & 3 & 0.33725 (0.50154) & 0.36138 & 0.36902 & 0.40102 & 0.42134 & 0.42379 & 0.09701 (0.14557) & 0.12299 & 0.13292 & 0.13793 & 0.14129 & 0.14234 \\
   & 4 & 0.29804 (0.50154) & 0.32804 & 0.34281 & 0.38394 & 0.39518 & 0.40851 & 0.08165 (0.14557) & 0.11641 & 0.12860 & 0.13528 & 0.13859 & 0.14056 \\
   & 5 & 0.27581 (0.50154) & 0.29750 & 0.32910 & 0.36624 & 0.38677 & 0.40368 & 0.07094 (0.14557) & 0.10757 & 0.12304 & 0.13683 & 0.13702 & 0.14018 \\
   & 6 & 0.24846 (0.50154) & 0.27839 & 0.31271 & 0.35373 & 0.37813 & 0.40260 & 0.06104 (0.14557) & 0.10094 & 0.12175 & 0.13277 & 0.13647 & 0.13890 \\
   & 7 & 0.22862 (0.50154) & 0.26604 & 0.30842 & 0.34452 & 0.37478 & 0.38630 & 0.05512 (0.14557) & 0.09838 & 0.12097 & 0.13183 & 0.13592 & 0.13628 \\
\hline
121 & 2 & 0.28949 (0.35443) & 0.29822 & 0.30810 & 0.31255 & 0.32344 & 0.32932 & 0.08435 (0.10227) & 0.09426 & 0.09746 & 0.09970 & 0.10056 & 0.10133 \\
   & 3 & 0.23654 (0.35443) & 0.25265 & 0.26628 & 0.28225 & 0.29285 & 0.30070 & 0.06963 (0.10227) & 0.08639 & 0.09464 & 0.09693 & 0.10009 & 0.10060 \\
   & 4 & 0.21310 (0.35443) & 0.22423 & 0.24683 & 0.26976 & 0.28280 & 0.29355 & 0.05827 (0.10227) & 0.08055 & 0.09153 & 0.09606 & 0.09839 & 0.09973 \\
   & 5 & 0.19131 (0.35443) & 0.20920 & 0.23369 & 0.25607 & 0.27441 & 0.28538 & 0.05021 (0.10227) & 0.07776 & 0.08846 & 0.09413 & 0.09750 & 0.09917 \\
   & 6 & 0.17390 (0.35443) & 0.19671 & 0.22461 & 0.24921 & 0.27179 & 0.27762 & 0.04423 (0.10227) & 0.07298 & 0.08723 & 0.09358 & 0.09713 & 0.09877 \\
   & 7 & 0.16238 (0.35443) & 0.18951 & 0.21484 & 0.24247 & 0.26622 & 0.27705 & 0.03773 (0.10227) & 0.06984 & 0.08404 & 0.09239 & 0.09518 & 0.09769 \\
\hline
\end{tabular}}
\end{table}

\begin{table}[htbp]
\centering
\caption{Coverage probabilities (nominal $95\%$) under OARSSD (imperfect ranking) and SRSD for $N(0,1)$ and $U(0,1)$. Values in parentheses are SRSD coverage.}
\label{tab:imperfect_cov_combined}
\scalebox{0.65}{\begin{tabular}{c c|c c c c c c|c c c c c c}
\hline
\multicolumn{2}{c|}{} & \multicolumn{6}{c|}{$N(0,1)$} & \multicolumn{6}{c}{$U(0,1)$} \\
\cline{3-14}
$n$ & $m$ & $\rho \approx 1.0000$ & $0.9535$ & $0.8944$ & $0.8165$ & $0.7559$ & $0.7071$ & $\rho \approx 1.0000$ & $0.6742$ & $0.5000$ & $0.3780$ & $0.3162$ & $0.2774$ \\
\hline
60 & 2 & 0.9428 (0.9377) & 0.9412 & 0.9392 & 0.9386 & 0.9383 & 0.9378 & 0.9387 (0.9367) & 0.9377 & 0.9377 & 0.9377 & 0.9370 & 0.9370 \\
   & 3 & 0.9433 (0.9377) & 0.9423 & 0.9417 & 0.9410 & 0.9400 & 0.9387 & 0.9397 (0.9367) & 0.9390 & 0.9383 & 0.9380 & 0.9377 & 0.9370 \\
   & 4 & 0.9440 (0.9377) & 0.9430 & 0.9420 & 0.9410 & 0.9407 & 0.9393 & 0.9403 (0.9367) & 0.9397 & 0.9383 & 0.9380 & 0.9377 & 0.9373 \\
   & 5 & 0.9443 (0.9377) & 0.9440 & 0.9437 & 0.9420 & 0.9410 & 0.9403 & 0.9407 (0.9367) & 0.9403 & 0.9387 & 0.9383 & 0.9377 & 0.9377 \\
   & 6 & 0.9453 (0.9377) & 0.9447 & 0.9443 & 0.9423 & 0.9413 & 0.9593 & 0.9410 (0.9367) & 0.9407 & 0.9393 & 0.9390 & 0.9390 & 0.9380 \\
   & 7 & 0.9491 (0.9377) & 0.9473 & 0.9456 & 0.9437 & 0.9424 & 0.9423 & 0.9420 (0.9367) & 0.9417 & 0.9407 & 0.9403 & 0.9393 & 0.9387 \\
\hline
121 & 2 & 0.9439 (0.9383) & 0.9430 & 0.9427 & 0.9410 & 0.9410 & 0.9393 & 0.9430 (0.9387) & 0.9427 & 0.9420 & 0.9413 & 0.9407 & 0.9390 \\
   & 3 & 0.9460 (0.9383) & 0.9560 & 0.9433 & 0.9417 & 0.9413 & 0.9410 & 0.9433 (0.9387) & 0.9427 & 0.9420 & 0.9413 & 0.9410 & 0.9410 \\
   & 4 & 0.9467 (0.9383) & 0.9450 & 0.9433 & 0.9427 & 0.9577 & 0.9410 & 0.9443 (0.9387) & 0.9437 & 0.9423 & 0.9420 & 0.9417 & 0.9413 \\
   & 5 & 0.9467 (0.9383) & 0.9450 & 0.9442 & 0.9427 & 0.9423 & 0.9420 & 0.9463 (0.9387) & 0.9440 & 0.9430 & 0.9427 & 0.9420 & 0.9413 \\
   & 6 & 0.9483 (0.9383) & 0.9467 & 0.9460 & 0.9443 & 0.9440 & 0.9423 & 0.9473 (0.9387) & 0.9460 & 0.9460 & 0.9450 & 0.9430 & 0.9430 \\
   & 7 & 0.9503 (0.9383) & 0.9513 & 0.9480 & 0.9457 & 0.9450 & 0.9447 & 0.9480 (0.9387) & 0.9527 & 0.9470 & 0.9467 & 0.9463 & 0.9437 \\
\hline
\end{tabular}}
\end{table}

\newpage
\section{OARSSD vs BRSSD under imperfect ranking}
\label{sec:imperfect_BRSS}

In this section we compare the performance of the proposed optimal allocation RSSD with imperfect ranking (OARSSD) against imperfect ranking BRSSD (BIRSSD). The same Dell–Clutter imperfect ranking model \cite{4} is used, with error variance $\tau^2 = 0, 0.1, 0.25, 0.5, \\0.75, 1$, corresponding to $\rho \approx 1.0000, 0.9535, 0.8944, 0.8165, 0.7559, 0.7071$ for $N(0,1)$ and $\rho \approx 1.0000, 0.6742, 0.5000, 0.3780, 0.3162, 0.2774$ for $U(0,1)$. For BRSSD, we set the number of cycles $r = 30$ and $r = 37$, which correspond to total sample sizes $n = m \times r$ that vary with $m$. OARSSD uses the same total $n$ as the corresponding BRSSD for each $(m,r)$ combination. The same normal and uniform distributions are used, with $10{,}000$ replications and nominal confidence level $95\%$.

\begin{figure}[htbp]
\centering
\includegraphics[width=1\textwidth]{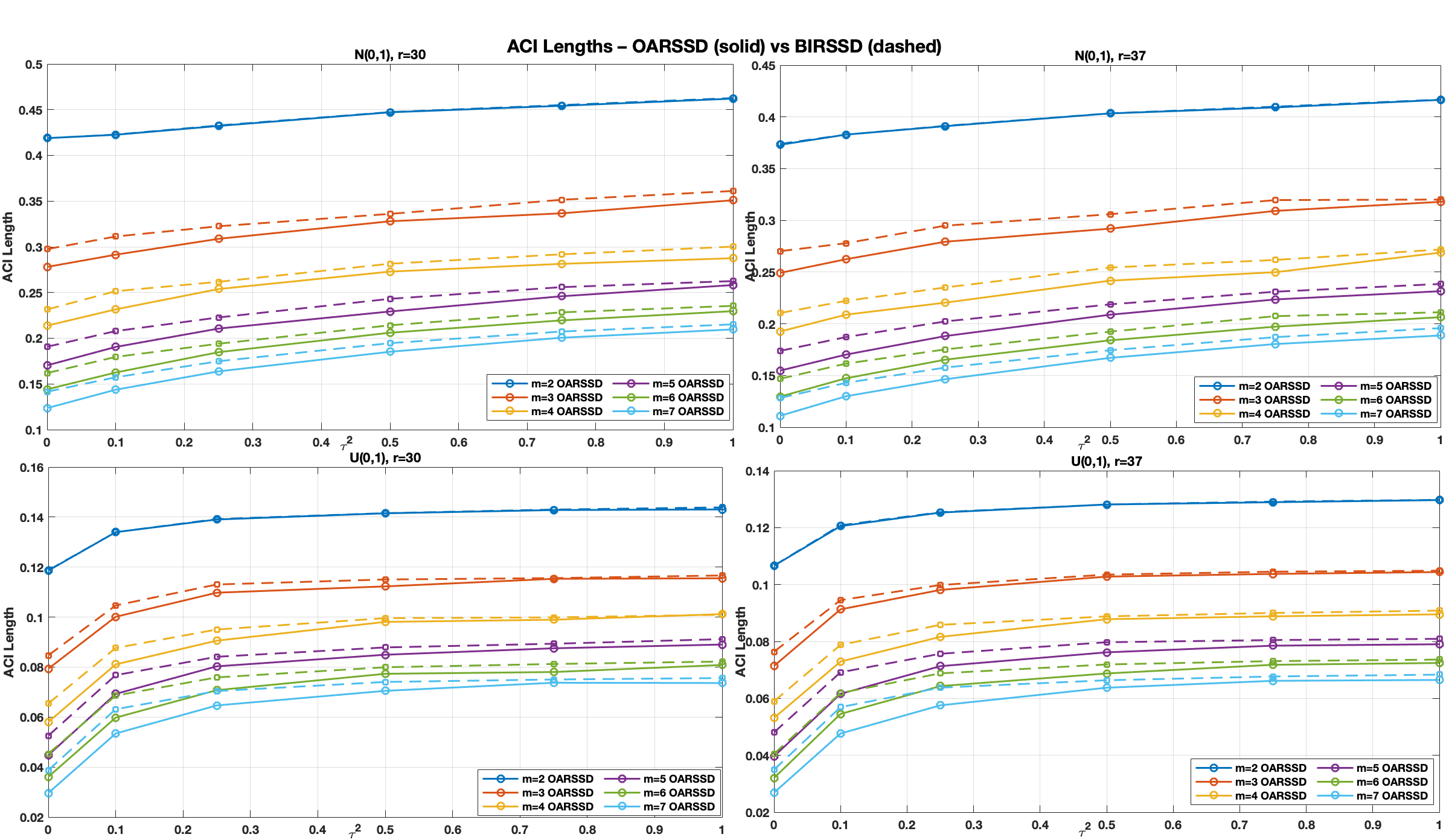}
\caption{Lengths of OARSSD (solid lines) vs BIRSSD (dashed lines) as functions of $\tau^2$ for $N(0,1)$ and $U(0,1)$ with $r=30$ and $r=37$.}
\label{fig:imperfect_BRSS_lengths}
\end{figure}

\begin{figure}[htbp]
\centering
\includegraphics[width=1\textwidth]{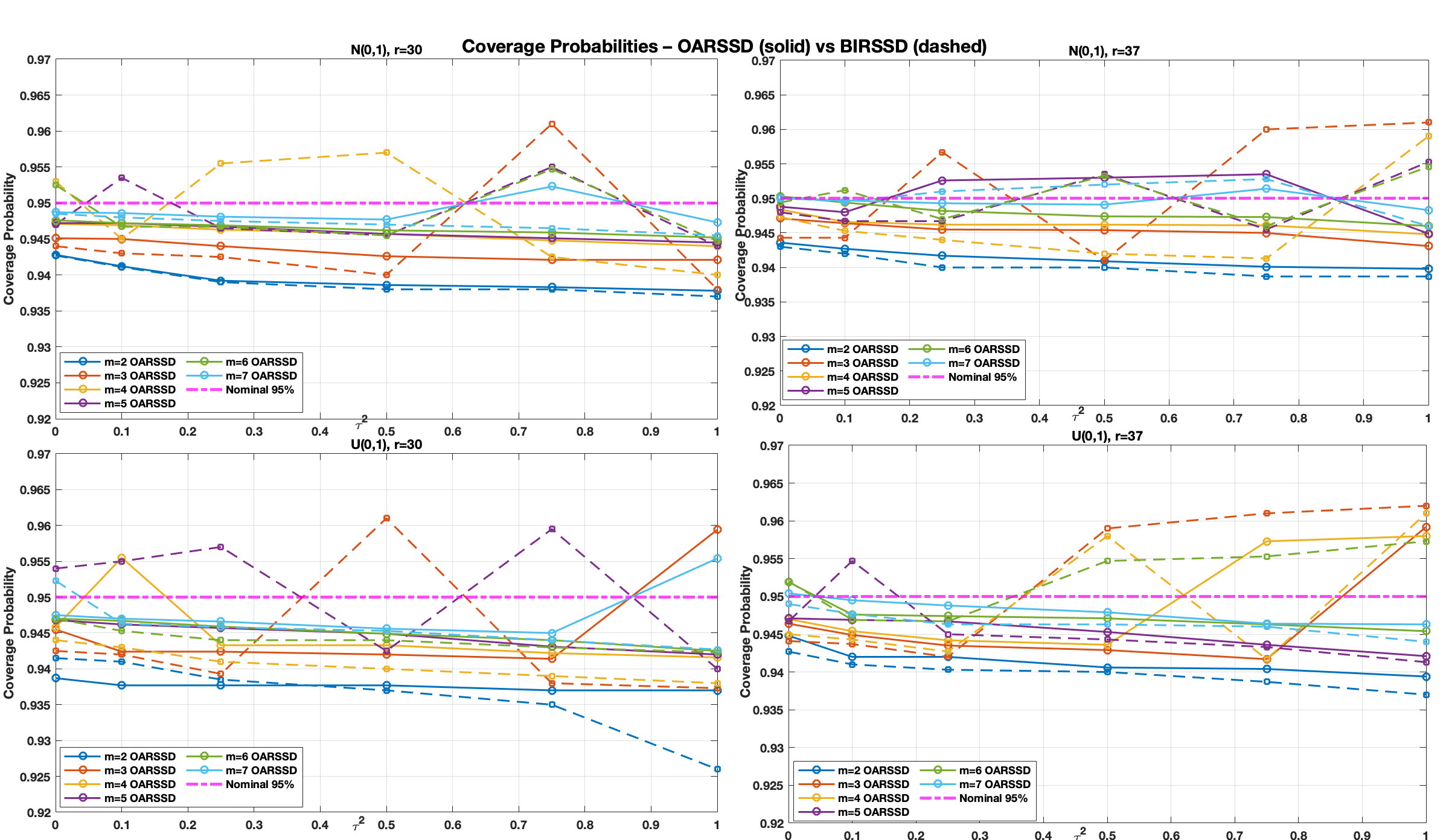}
\caption{Coverage probabilities of OARSSD (solid lines) vs BIRSSD (dashed lines) as functions of $\tau^2$. The nominal $95\%$ level is shown as a dashed line.}
\label{fig:imperfect_BRSS_coverage}
\end{figure}

\begin{example}[Normal distribution $N(0,1)$]
Tables~\ref{tab:imperfect_BRSS_length_combined} and~\ref{tab:imperfect_BRSS_cov_combined} (upper panels) report the simulated lengths and coverage probabilities, respectively, for the normal distribution. Figures~\ref{fig:imperfect_BRSS_lengths} and~\ref{fig:imperfect_BRSS_coverage} illustrate the numerical results. For the normal distribution, the following observations can be made:
\begin{itemize}
\item Under perfect ranking ($\rho \approx 1.0000$), OARSSD yields shorter intervals than BIRSSD for all $m \ge 3$, with improvements ranging from about $6\%$ to $14\%$.
\item As $\rho$ decreases, lengths of both designs increase, but OARSSD maintains a consistent advantage. For $r=30$, $m=7$, $\rho \approx 0.7071$, OARSSD length $0.20966$ vs BIRSSD $0.21519$ (reduction $\approx 2.6\%$).
\item The relative advantage is largest for intermediate $\rho$ (e.g., $0.9535$–$0.8165$) and for larger $m$.
\item For $m=2$, the two designs perform almost identically, as expected.
\item At $\rho \approx 1.0000$, OARSSD coverage is generally closer to the nominal $95\%$ than BIRSSD, often within $\pm 0.005$ of $0.95$.
\item As $\rho$ decreases, coverage degrades slightly, but OARSSD remains more accurate. For $r=30$, $m=7$, $\rho \approx 0.7071$, OARSSD coverage $0.9473$ vs BIRSSD $0.9455$.
\end{itemize}
\end{example}

\begin{example}[Uniform distribution $U(0,1)$]
Tables~\ref{tab:imperfect_BRSS_length_combined} and~\ref{tab:imperfect_BRSS_cov_combined} (lower panels) report the simulated lengths and coverage probabilities, respectively, for the uniform distribution. Figures~\ref{fig:imperfect_BRSS_lengths} and~\ref{fig:imperfect_BRSS_coverage} illustrate the numerical results. The patterns are similar, with even larger gains for OARSSD due to faster decay of order statistic variances. Notably, for $m=5$, $r=30$, $\rho \approx 0.3780$, BIRSSD exhibits over‑coverage ($0.9425$) while OARSSD gives $0.9449$, much closer to $0.95$. Coverage under OARSSD remains remarkably stable across $\rho$.
\end{example}

\begin{remark}
The comparison under imperfect ranking confirms that OARSSD outperforms BIRSSD in both length and coverage accuracy. The gains are more pronounced for larger set sizes $m$ and for intermediate error levels. These results demonstrate that OARSSD is not only theoretically superior but also practically useful in realistic scenarios where ranking errors are inevitable.
\end{remark}

\begin{table}[htbp]
\centering
\caption{Lengths of the ACIs under OARSSD and BRSSD with imperfect ranking for $N(0,1)$ and $U(0,1)$. Values in parentheses are the BRSSD lengths.}
\label{tab:imperfect_BRSS_length_combined}
\scalebox{0.7}{\begin{tabular}{c c c c c c c c}
\hline
\multicolumn{8}{c}{$N(0,1)$} \\
\hline
$r$ & $m$ & $\rho \approx 1.0000$ & $\rho \approx 0.9535$ & $\rho \approx 0.8944$ & $\rho \approx 0.8165$ & $\rho \approx 0.7559$ & $\rho \approx 0.7071$ \\
\hline
30 & 2 & 0.41885 (0.41888) & 0.42256 (0.42275) & 0.43223 (0.43269) & 0.44715 (0.44734) & 0.45425 (0.45499) & 0.46211 (0.46265) \\
   & 3 & 0.27800 (0.29747) & 0.29138 (0.31127) & 0.30873 (0.32247) & 0.32793 (0.33601) & 0.33663 (0.35146) & 0.35092 (0.36107) \\
   & 4 & 0.21375 (0.23147) & 0.23159 (0.25150) & 0.25381 (0.26171) & 0.27287 (0.28149) & 0.28136 (0.29178) & 0.28754 (0.30018) \\
   & 5 & 0.17034 (0.19071) & 0.19047 (0.20782) & 0.21056 (0.22275) & 0.22927 (0.24312) & 0.24592 (0.25588) & 0.25819 (0.26252) \\
   & 6 & 0.14409 (0.16192) & 0.16250 (0.17955) & 0.18473 (0.19399) & 0.20603 (0.21416) & 0.21953 (0.22831) & 0.22961 (0.23540) \\
   & 7 & 0.12359 (0.14152) & 0.14368 (0.15728) & 0.16376 (0.17484) & 0.18520 (0.19463) & 0.20054 (0.20733) & 0.20966 (0.21519) \\
\hline
37 & 2 & 0.37307 (0.37385) & 0.38287 (0.38289) & 0.39104 (0.39131) & 0.40339 (0.40348) & 0.40917 (0.40987) & 0.41646 (0.41668) \\
   & 3 & 0.24921 (0.27021) & 0.26243 (0.27789) & 0.27931 (0.29485) & 0.29199 (0.30590) & 0.30914 (0.31960) & 0.31790 (0.32008) \\
   & 4 & 0.19253 (0.21045) & 0.20882 (0.22216) & 0.22042 (0.23511) & 0.24172 (0.25439) & 0.24988 (0.26172) & 0.26882 (0.27182) \\
   & 5 & 0.15474 (0.17381) & 0.17025 (0.18718) & 0.18812 (0.20228) & 0.20879 (0.21877) & 0.22356 (0.23102) & 0.23152 (0.23851) \\
   & 6 & 0.12960 (0.14682) & 0.14734 (0.16151) & 0.16529 (0.17524) & 0.18404 (0.19243) & 0.19723 (0.20740) & 0.20638 (0.21112) \\
   & 7 & 0.11103 (0.12827) & 0.12996 (0.14295) & 0.14638 (0.15767) & 0.16709 (0.17444) & 0.18045 (0.18710) & 0.18868 (0.19579) \\
\hline
\multicolumn{8}{c}{$U(0,1)$} \\
\hline
$r$ & $m$ & $\rho \approx 1.0000$ & $\rho \approx 0.6742$ & $\rho \approx 0.5000$ & $\rho \approx 0.3780$ & $\rho \approx 0.3162$ & $\rho \approx 0.2774$ \\
\hline
30 & 2 & 0.11859 (0.11872) & 0.13396 (0.13397) & 0.13903 (0.13919) & 0.14151 (0.14156) & 0.14281 (0.14299) & 0.14305 (0.14386) \\
   & 3 & 0.07934 (0.08468) & 0.10011 (0.10465) & 0.10975 (0.11304) & 0.11227 (0.11504) & 0.11530 (0.11558) & 0.11550 (0.11664) \\
   & 4 & 0.05804 (0.06541) & 0.08107 (0.08764) & 0.09057 (0.09502) & 0.09807 (0.09956) & 0.09894 (0.09988) & 0.10055 (0.10075) \\
   & 5 & 0.04478 (0.05255) & 0.06926 (0.07676) & 0.08030 (0.08411) & 0.08493 (0.08786) & 0.08751 (0.08933) & 0.08901 (0.09117) \\
   & 6 & 0.03609 (0.04534) & 0.05977 (0.06860) & 0.07076 (0.07587) & 0.07731 (0.07993) & 0.07802 (0.08123) & 0.08083 (0.08221) \\
   & 7 & 0.02961 (0.03877) & 0.05343 (0.06314) & 0.06465 (0.07041) & 0.07049 (0.07405) & 0.07373 (0.07503) & 0.07362 (0.07561) \\
\hline
37 & 2 & 0.10660 (0.10665) & 0.12052 (0.12080) & 0.12529 (0.12541) & 0.12812 (0.12813) & 0.12893 (0.12913) & 0.12968 (0.12974) \\
   & 3 & 0.07140 (0.07639) & 0.09128 (0.09453) & 0.09811 (0.09984) & 0.10279 (0.10349) & 0.10373 (0.10451) & 0.10439 (0.10486) \\
   & 4 & 0.05314 (0.05898) & 0.07294 (0.07880) & 0.08162 (0.08585) & 0.08782 (0.08881) & 0.08883 (0.09002) & 0.08954 (0.09084) \\
   & 5 & 0.03964 (0.04806) & 0.06160 (0.06917) & 0.07132 (0.07568) & 0.07618 (0.07973) & 0.07852 (0.08050) & 0.07902 (0.08092) \\
   & 6 & 0.03204 (0.04054) & 0.05454 (0.06190) & 0.06432 (0.06880) & 0.06876 (0.07192) & 0.07181 (0.07310) & 0.07244 (0.07364) \\
   & 7 & 0.02687 (0.03492) & 0.04767 (0.05693) & 0.05756 (0.06378) & 0.06375 (0.06637) & 0.06617 (0.06770) & 0.06648 (0.06835) \\
\hline
\end{tabular}}
\end{table}

\begin{table}[htbp]
\centering
\caption{Coverage probabilities (nominal $95\%$) under OARSSD and BRSSD with imperfect ranking for $N(0,1)$ and $U(0,1)$. Values in parentheses are BRSSD coverage.}
\label{tab:imperfect_BRSS_cov_combined}
\scalebox{0.7}{\begin{tabular}{c c c c c c c c}
\hline
\multicolumn{8}{c}{$N(0,1)$} \\
\hline
$r$ & $m$ & $\rho \approx 1.0000$ & $\rho \approx 0.9535$ & $\rho \approx 0.8944$ & $\rho \approx 0.8165$ & $\rho \approx 0.7559$ & $\rho \approx 0.7071$ \\
\hline
30 & 2 & 0.9428 (0.9427) & 0.9412 (0.9411) & 0.9392 (0.9390) & 0.9386 (0.9380) & 0.9383 (0.9380) & 0.9378 (0.9370) \\
   & 3 & 0.9451 (0.9440) & 0.9450 (0.9430) & 0.9440 (0.9425) & 0.9426 (0.9400) & 0.9421 (0.9610) & 0.9421 (0.9380) \\
   & 4 & 0.9471 (0.9530) & 0.9469 (0.9450) & 0.9463 (0.9555) & 0.9457 (0.9570) & 0.9448 (0.9425) & 0.9440 (0.9400) \\
   & 5 & 0.9472 (0.9470) & 0.9472 (0.9535) & 0.9467 (0.9465) & 0.9457 (0.9455) & 0.9451 (0.9550) & 0.9445 (0.9440) \\
   & 6 & 0.9476 (0.9525) & 0.9472 (0.9467) & 0.9469 (0.9467) & 0.9462 (0.9455) & 0.9459 (0.9547) & 0.9452 (0.9447) \\
   & 7 & 0.9487 (0.9485) & 0.9486 (0.9480) & 0.9481 (0.9475) & 0.9477 (0.9470) & 0.9523 (0.9465) & 0.9473 (0.9455) \\
\hline
37 & 2 & 0.9436 (0.9430) & 0.9427 (0.9420) & 0.9417 (0.9400) & 0.9409 (0.9400) & 0.9401 (0.9387) & 0.9398 (0.9387) \\
   & 3 & 0.9471 (0.9443) & 0.9464 (0.9443) & 0.9455 (0.9567) & 0.9454 (0.9410) & 0.9450 (0.9600) & 0.9431 (0.9610) \\
   & 4 & 0.9484 (0.9473) & 0.9466 (0.9453) & 0.9462 (0.9440) & 0.9462 (0.9420) & 0.9461 (0.9413) & 0.9448 (0.9590) \\
   & 5 & 0.9488 (0.9480) & 0.9480 (0.9467) & 0.9526 (0.9467) & 0.9530 (0.9535) & 0.9535 (0.9455) & 0.9449 (0.9553) \\
   & 6 & 0.9503 (0.9494) & 0.9494 (0.9512) & 0.9482 (0.9470) & 0.9474 (0.9533) & 0.9473 (0.9460) & 0.9460 (0.9546) \\
   & 7 & 0.9500 (0.9501) & 0.9497 (0.9495) & 0.9493 (0.9510) & 0.9491 (0.9520) & 0.9514 (0.9528) & 0.9483 (0.9460) \\
\hline
\multicolumn{8}{c}{$U(0,1)$} \\
\hline
$r$ & $m$ & $\rho \approx 1.0000$ & $\rho \approx 0.6742$ & $\rho \approx 0.5000$ & $\rho \approx 0.3780$ & $\rho \approx 0.3162$ & $\rho \approx 0.2774$ \\
\hline
30 & 2 & 0.9387 (0.9415) & 0.9377 (0.9410) & 0.9377 (0.9385) & 0.9377 (0.9370) & 0.9370 (0.9350) & 0.9370 (0.9260) \\
   & 3 & 0.9455 (0.9425) & 0.9424 (0.9420) & 0.9424 (0.9393) & 0.9420 (0.9610) & 0.9414 (0.9380) & 0.9594 (0.9373) \\
   & 4 & 0.9458 (0.9440) & 0.9555 (0.9430) & 0.9433 (0.9410) & 0.9433 (0.9400) & 0.9422 (0.9390) & 0.9416 (0.9380) \\
   & 5 & 0.9468 (0.9540) & 0.9462 (0.9550) & 0.9457 (0.9570) & 0.9449 (0.9425) & 0.9431 (0.9595) & 0.9420 (0.9400) \\
   & 6 & 0.9470 (0.9470) & 0.9467 (0.9453) & 0.9459 (0.9440) & 0.9449 (0.9440) & 0.9440 (0.9430) & 0.9425 (0.9423) \\
   & 7 & 0.9475 (0.9523) & 0.9470 (0.9463) & 0.9466 (0.9458) & 0.9456 (0.9453) & 0.9450 (0.9440) & 0.9554 (0.9427) \\
\hline
37 & 2 & 0.9448 (0.9427) & 0.9420 (0.9410) & 0.9420 (0.9403) & 0.9406 (0.9400) & 0.9404 (0.9387) & 0.9394 (0.9370) \\
   & 3 & 0.9464 (0.9441) & 0.9449 (0.9437) & 0.9435 (0.9420) & 0.9429 (0.9590) & 0.9417 (0.9610) & 0.9592 (0.9620) \\
   & 4 & 0.9470 (0.9450) & 0.9454 (0.9443) & 0.9442 (0.9427) & 0.9436 (0.9580) & 0.9573 (0.9417) & 0.9580 (0.9610) \\
   & 5 & 0.9471 (0.9467) & 0.9469 (0.9547) & 0.9467 (0.9450) & 0.9453 (0.9443) & 0.9436 (0.9433) & 0.9421 (0.9413) \\
   & 6 & 0.9519 (0.9520) & 0.9476 (0.9469) & 0.9474 (0.9467) & 0.9471 (0.9547) & 0.9463 (0.9553) & 0.9454 (0.9573) \\
   & 7 & 0.9504 (0.9490) & 0.9495 (0.9477) & 0.9488 (0.9463) & 0.9479 (0.9463) & 0.9464 (0.9460) & 0.9463 (0.9440) \\
\hline
\end{tabular}}
\end{table}

\section{A real data application}
In this section, we carry out a real-data illustration using the Stigler-corrected chest circumference data reported in \cite{52}. The dataset includes chest circumferences of 5732 Scottish soldiers, which exhibits approximate normality, and serves as a realistic finite population to evaluate the proposed asymptotic interval estimation procedures for OARSSD.

Since the data do not follow a normal distribution exactly and $m$ is even, the length of the asymptotic $100(1-\alpha)\%$ confidence interval for $\mu$ based on ${{\hat \mu }_{\frac{m}{2}}}(n)$ is computed by Equation \eqref{eq:no_exact_normality} for any $\alpha\in(0,1)$~:
\begin{align}\label{eq:no_exact_normality_realdata}
{L_{{{\hat \mu }_{\frac{m}{2}}}(n)}} = 2{z_{\alpha /2}}\sqrt {\frac{1}{{2n}}(\widehat {\sigma _{(\frac{m}{2}:m)}^2} + \widehat {\sigma _{(\frac{m}{2} + 1:m)}^2})} 
\end{align}

For the analysis, we consider different values of $m(2, 3, 4, 5, 6, 7)$ and set $r = 30,37$. We draw with-replacement random samples of size $n=mr$ from the 5732 data points using three different sampling schemes: SRSD , BRSSD and OARSSD. Monte Carlo simulation is done with 10,000 repetitions for different set sizes using the three different sampling schemes. The result of the comparions are presented in Table \ref{tab:length_real_data_chest}. It shows that OARSSD yields consistently shorter intervals than SRSD and BRSSD.

\begin{table}[htbp]
	\centering
	\caption{Lengths of the ACIs under SRSD, BRSSD and OARSSD for the real data.}
	\label{tab:length_real_data_chest}
	\begin{tabular}{c c l c c|c c l c c}
		\hline
		\multicolumn{5}{c|}{$SRSD~vs~OARSSD$} & \multicolumn{5}{c}{$BRSSD~vs~OARSSD$} \\
		\cline{1-5} \cline{6-10}
		$n$ & $m$ & $(r_1,\dots,r_m)$ & $L_{\text{SRSD}}$ & $L_{\text{OARSSD}}$ & $r$ & $m$ & $(r_1,\dots,r_m)$ & $L_{\text{BRSSD}}$ & $L_{\text{OARSSD}}$ \\
		\hline
		60 & 2 & (30,30) & 1.04909 & 0.87482 & 30 & 2 & (30,30) & 0.87699 & 0.87027 \\
		& 3 & (0,60,0) & 1.04909 & 0.69779 &    & 3 & (0,90,0) & 0.62634 & 0.57167 \\
		& 4 & (0,30,30,0) & 1.04909 & 0.63419 &    & 4 & (0,60,60,0) & 0.49051 & 0.44865 \\
		& 5 & (0,0,60,0,0) & 1.04909 & 0.57358 &    & 5 & (0,0,150,0,0) & 0.40608 & 0.36075 \\
		& 6 & (0,0,30,30,0,0) & 1.04909 & 0.52529 &    & 6 & (0,0,90,90,0,0) & 0.34389 & 0.30547 \\
		& 7 & (0,0,0,60,0,0,0) & 1.04909 & 0.49298 &    & 7 & (0,0,0,210,0,0,0) & 0.30436 & 0.26453\\
		\hline
		121 & 2 & (60,61) & 0.73756 & 0.61518 & 37 & 2 & (37,37) & 0.78208 & 0.78020 \\
		& 3 & (0,121,0) & 0.73756 & 0.49819 &    & 3 & (0,111,0) & 0.56836 & 0.51327 \\
		& 4 & (0,60,61,0) & 0.73756 & 0.44943 &    & 4 & (0,74,74,0) & 0.43834 & 0.40404 \\
		& 5 & (0,0,121,0,0) & 0.73756 & 0.40031 &    & 5 & (0,0,185,0,0) & 0.36918 & 0.32343 \\
		& 6 & (0,0,60,61,0,0) & 0.73756 & 0.37700 &    & 6 & (0,0,111,111,0,0) & 0.31063 & 0.27560 \\
		& 7 & (0,0,0,121,0,0,0) & 0.73756 & 0.34834 &    & 7 & (0,0,0,259,0,0,0) & 0.27448 & 0.23680 \\
		\hline
	\end{tabular}
\end{table}
\section{A discussion for uniform distribution}
\label{sec:uniform}

According to ~\cite{25}, for the uniform distribution the optimal allocation with sample size $n=r_1+r_m$ is
$\{X_{(1:m)1},X_{(1:m)2},\ldots,X_{(1:m)r_1},X_{(m:m)1},X_{(m:m)2},\ldots,X_{(m:m)r_m}\}$.
Based on this OARSSD sample, the optimal estimator of the population mean and its asymptotic variance are respectively
\begin{align*}
\hat\mu_1(n)
= \frac{1}{2}\left(\frac{1}{r_1}\sum_{k=1}^{r_1}X_{(1:m)k}
+ \frac{1}{r_m}\sum_{k=1}^{r_m}X_{(m:m)k}\right)
\end{align*}
and
\begin{align*}
\Var\!\left(\hat\mu_1(n)\right)
= \frac{\sigma^2_{(1:m)}}{n}.
\end{align*}

Let $X_{(1:n)}^{*} \le X_{(2:n)}^{*} \le \cdots \le X_{(n:n)}^{*}$ denote the ordered sample obtained by arranging $\{X_{(1:m)1},X_{(1:m)2},\ldots,X_{(1:m)r_1},X_{(m:m)1},X_{(m:m)2},\ldots,X_{(m:m)r_m}\}$ in increasing order of magnitude. The estimator of the population mean constructed from this ordered sample is
\[
\hat\mu_{*}
= \frac{X_{(1:n)}^{*}+X_{(n:n)}^{*}}{2}.
\]
From~\cite{BL2008}, we know
\[
X_{(1:n)}^{*}-\mu
\stackrel{d}{=} -\bigl(X_{(n:n)}^{*}-\mu\bigr).
\]
Then
\[
\E\!\left(\hat\mu_{*}\right)=\mu
\]
and
\[
\Var\!\left(\hat\mu_{*}\right)
=\frac{1}{4}\left(
\sigma^{*}_{(1:n)}+\sigma^{*}_{(n:n)}
+2\sigma^{*}_{(1,n:n)}\right),
\]
where
\begin{align}
\sigma^{*}_{(1:n)}
&=\Var\!\left(X^{*}_{(1:n)}\right), \notag\\
\sigma^{*}_{(n:n)}
&=\Var\!\left(X^{*}_{(n:n)}\right), \notag\\
\sigma^{*}_{(1,n:n)}
&=\Cov\!\left(X^{*}_{(1:n)},X^{*}_{(n:n)}\right). \notag
\end{align}
Then the efficiency of $\hat\mu_1(n)$ relative to $\hat\mu_{*}$ is
\[
\mathrm{eff}
=\frac{\Var\!\left(\hat\mu_1(n)\right)}
{\Var\!\left(\hat\mu_{*}\right)} .
\]
We simulated the efficiency results for the uniform distribution $U(0,1)$ numerically and summarized them in Tables~\ref{tab:exact}. From the tables it can be seen that $\hat\mu_{*}$ is more efficient than $\hat\mu_1(n)$.

\begin{table}[htbp]
	\centering\small
	\caption{The efficiency of $\hat\mu_1(n)$ relative to $\hat\mu_{*}$ under $U(0,1)$.}
	\label{tab:exact}
	\begin{tabular}{ccccccc}
		\toprule
		$n$ & $m=2$ & $m=3$ & $m=4$ & $m=5$ & $m=6$ & $m=7$ \\
		\midrule
		60  & 7.68891  & 10.57754 & 13.37951 & 15.09431 & 16.60199 & 18.39624 \\
		121 & 14.66312 & 20.92216 & 26.99558 & 31.16215 & 33.96103 & 36.21045 \\
		\bottomrule
	\end{tabular}
\end{table}

\section{Conclusion and future work}
\label{sec:conclusions}

In this paper we have developed a complete asymptotic theory for the best linear unbiased estimators (BLUEs) of the population mean under optimal allocation ranked set sampling design (RSSD) for symmetric distributions. This work fills a significant gap left by \cite{25}, who provided the optimal allocation and finite‑sample variances but did not investigate large‑sample properties.

We proved the weak consistency of the BLUEs $\hat\mu_j(n)$, $\hat\mu_M(n)$, and $\hat\mu_{\text{mix}}$ for all three optimal allocation cases. The proofs rely on Chebyshev’s inequality and the fact that the variances are $O(1/n)$.  We established asymptotic normality for each estimator, showing that $\sqrt{n}\bigl(\hat\mu - \mu\bigr) \xrightarrow{d} N\bigl(0,\sigma_{(j:m)}^2\bigr),$ where $\sigma_{(j:m)}^2$ is the variance of the $j$‑th order statistic (the rank with smallest variance among the first $M$ ranks). The proofs used the central limit theorem for i.i.d. observations, Slutsky’s theorem, and the symmetry property $\sigma_{(j:m)}^2 = \sigma_{(m-j+1:m)}^2$.  We constructed explicit asymptotic confidence intervals (ACIs) for the population mean based on these BLUEs, and provided unbiased estimators of the asymptotic variances using the sample variances of the measured order statistics.  We extended the theoretical results to the realistic scenario of imperfect ranking using the Dell–Clutter error model \cite{4}. The proposed ACIs remain valid because the estimators stay linear and unbiased, and the asymptotic normality continues to hold. Finally, a data analysis with real data validates our theoretical findings.
 
Extensive simulations for the normal $N(0,1)$ and uniform $U(0,1)$ distributions under both perfect and imperfect ranking revealed:  {\it Comparison with SRSD:} Under perfect ranking, the optimal allocation ACIs are substantially shorter than SRSD intervals (up to $54\%$ reduction for $m=7$, $n=60$) and achieve coverage probabilities much closer to the nominal $95\%$ level.  {\it Comparison with BRSSD:} The optimal allocation ACIs also outperform balanced RSSD, with length reductions of $6\%$–$24\%$ and more accurate coverage, especially for larger set sizes $m$.  {\it Performance of imperfect ranking:} When ranking errors, the optimal allocation ACIs remain shorter than both SRSD and BRSSD intervals, and maintain coverage probabilities within $0.5\%$–$1\%$ of the nominal level in many cases. The relative advantage persists across all error levels.  {\it Effect of parameters:} The efficiency gains increase with set size $m$ and sample size $n$, and are more pronounced for the uniform distribution (where order statistic variances decrease rapidly) than for the normal distribution. Moreover, Section~\ref{sec:uniform} shows that the estimator $\hat\mu_{*}$ is more efficient than $\hat\mu_1(n)$ for $U(0,1)$.

The proposed optimal allocation RSSD provides a practical, theoretically grounded tool for high‑precision interval estimation of the population mean when the underlying distribution is known (or assumed) to be symmetric. Key practical benefits include:  {\it No additional sampling cost:} The efficiency gains come solely from optimal allocation of the measured ranks, not from increasing the sample size.  {\it Imperfect ranking:} The method works well even when ranking is imperfect, making it suitable for real‑world applications where perfect ranking is unattainable (e.g., environmental monitoring, agricultural field trials, medical screening).  {\it Simplicity:} The ACIs are easy to compute using standard formulas, requiring only the sample means and variances of the selected order statistics.

While this paper makes substantial progress, several limitations and extensions remain:
\begin{itemize}
\item {\it Extension to finite mixture models and heterogeneous populations.} This study assumes observations originate from a single homogeneous distribution. However, real‑world scenarios often involve heterogeneous populations where data arise from multiple distributions without clear identification of their source components. A promising direction is extending the optimal RSS framework to accommodate finite mixtures of both identical and non‑identical distributions \citep{45,46,47}. This would include developing allocation strategies and estimation procedures for univariate and multivariate mixture models, addressing practical challenges in ecological studies, medical diagnostics, and market segmentation.

\item {\it Generalization to generalized order statistics (GOS).} Generalized order statistics, introduced by \cite{48}, provide a unifying framework encompassing ordinary order statistics, sequential order statistics, progressive Type‑II censored order statistics, record values, $k$‑record values, and Pfeifer’s records. Recent developments in GOS theory \citep{49,50,51} suggest a valuable extension: generalizing the optimal RSS framework to the broad class of GOS. This would unify our results across diverse sampling and censoring schemes prevalent in reliability testing and survival analysis. Developing estimators under GOS‑based imperfect extreme RSS designs represents a significant theoretical advancement with direct applications to progressively censored life‑testing experiments and record‑value monitoring systems.
\item {\it Other extensions.} The optimal allocation theory and asymptotic results rely on the symmetry of the underlying distribution and perfect ranking. Future work could explore optimal allocation under asymmetric distributions and imperfect ranking, and the construction of confidence intervals for mean residual lifetime. The current study focuses on the population mean. Extensions to estimation of variance, quantiles, or distribution functions under optimal allocation RSS would be valuable.  We adopted the classical Dell–Clutter model. Other models (e.g., judgment ranking with fixed or random errors) could be investigated to assess the sensitivity of the ACIs to different error structures.  The proposed ACIs could be compared with intervals based on maximum likelihood or Bayesian methods under the same sampling design to evaluate relative efficiency and robustness.  In practice, $\sigma_{(i:m)}^2$ are unknown. A two‑stage procedure that estimates the variances from a pilot sample and then allocates optimally could be developed and studied asymptotically.
  \end{itemize}
\section*{Funding}
This work was supported by the National Natural Science Foundation of China with no. of (Grant Nos.12661054 and 12261036); the BNBU Research Grants with no. of (R201912 and R202010); the Curriculum Development and Teaching Enhancement with no. of (UICR0400046-21CTL); the Guangdong Provincial/Zhuhai Key Laboratory of Interdisciplinary Research and Application for Data Science, BNBU with no. of (2022B1212010006); and Guangdong Higher Education Upgrading Plan (2021-2025) with no. of (UICR0400001-22); and the Hunan Provincial Postgraduate Research and Innovation Project with no. of (CX20261562).
\section*{Disclosure statement}
There is no conflict of interest.
\section*{Data availability statement}
 The authors confirm that the data supporting the findings of this study are available within the article.
 \section*{Acknowledgment}
The authors acknowledge the use of DeepSeek for assistance with English grammar and language refinement in certain sections of the paper.


\end{document}